\documentclass{amsart}
\usepackage{enumerate,enumitem}
\usepackage{amsthm, amssymb, amsmath}
\usepackage[initials, non-compressed-cites]{amsrefs}
\usepackage{graphicx, tikz}
\usetikzlibrary{calc,patterns,angles, quotes}
\usepackage{mathrsfs}
\usepackage{mathtools}
\usepackage{tabularx}
\usepackage{fancyhdr}
\usepackage{xcolor}
\usepackage{hyperref}
\usepackage{a4wide}

\usepackage{pdfcomment}

\hypersetup{
	colorlinks,
	linkcolor={red!75!black},
	citecolor={blue!70!black},
	urlcolor={blue!80!black},
	pdflang={en-US},
	pdftitle={Universal coverings, lifts of translations and holomorphic iteration},
	pdfauthor={Dimitrios Betsakos, Argyrios Christodoulou, Konstantinos Zarvalis},
	pdfsubject={Mathematics},
	pdfkeywords={Koenigs domain, universal covering map, Abel functional equation, holomorphic iteration, backward dynamics, inner function}
}

\newtheorem{theorem}{Theorem}[section]
\newtheorem{prop}[theorem]{Proposition}
\newtheorem{cor}[theorem]{Corollary}
\newtheorem{lm}[theorem]{Lemma}
\newtheorem{conj}[theorem]{Conjecture}

\theoremstyle{definition}
\newtheorem{definition}[theorem]{Definition}
\newtheorem{rem}[theorem]{Remark}
\newtheorem{ex}[theorem]{Example}

\newcommand{\D}{\mathbb{D}}
\newcommand{\C}{\mathbb{C}}
\newcommand{\R}{\mathbb{R}}
\newcommand{\N}{\mathbb{N}}
\newcommand{\Z}{\mathbb{Z}}

\makeatletter
\newcommand{\dotminus}{\mathbin{\text{\@dotminus}}}

\newcommand{\@dotminus}{%
  \ooalign{\hidewidth\raise1ex\hbox{.}\hidewidth\cr$\m@th-$\cr}%
}
\makeatother

\renewcommand{\epsilon}{\varepsilon}
\let\Im\relax
\DeclareMathOperator{\Im}{Im}
\let\Re\relax
\DeclareMathOperator{\Re}{Re}

\numberwithin{equation}{section}

\title[Universal coverings and  holomorphic iteration]{Universal coverings, lifts of translations, and holomorphic iteration}
\author[D. Betsakos]{Dimitrios Betsakos}
\address{Department of Mathematics, Aristotle University of Thessaloniki, 54124, Thessaloniki, Greece}
\email{betsakos@math.auth.gr}
\author[A. Christodoulou]{Argyrios Christodoulou}
\address{Department of Mathematics, Aristotle University of Thessaloniki, 54124, Thessaloniki, Greece}
\email{argyriac@math.auth.gr}
\author[K. Zarvalis]{Konstantinos Zarvalis}
\address{Department of Mathematics, Aristotle University of Thessaloniki, 54124, Thessaloniki, Greece}
\email{zarkonath@math.auth.gr}
\subjclass[2020]{Primary: 37F50, 30D05; Secondary: 30F45}
\keywords{Koenigs domain; universal covering map; Abel functional equation; holomorphic iteration; backward dynamics; inner function}
\thanks{\textit{AI disclaimer}. No AI tools were used in the production of this work.}
\thanks{\textit{Grant information}. A. C. is supported by the European Union (ERC, GRComPaS, Grant Agreement no. 101214615). Views and opinions expressed are however those of the author only and do not necessarily reflect those of the European Union or the European Research Council. Neither the European Union nor the granting authority can be held responsible for them.}

\begin{document}
	\begin{abstract}
		Suppose that $\Omega$ is a proper subdomain of the complex plane with $\Omega+1\subset\Omega$. By lifting the translation $w\mapsto w+1$, under a universal covering map of $\Omega$, one can define a holomorphic self-map $\phi$ of the unit disc which satisfies Abel's functional equation and has a boundary attracting fixed point. In this work, we examine how the geometry of $\Omega$ affects the dynamical properties of $\phi$. In particular,  we provide a complete characterization for the type of $\phi$ (parabolic or hyperbolic), thus solving a problem posed by Contreras, D\'{i}az-Madrigal, and Pommerenke. We also determine a geometric necessary and sufficient condition which guarantees that $\phi$ is an inner function. Finally, we study the backward dynamics of $\phi$ and use our results to prove that when $\phi$ is univalent, all backward iteration sequences of bounded step have the same height, thus settling a conjecture of Poggi-Corradini.
	\end{abstract}
	\maketitle
\section{Introduction}

Let $\phi:\D\to\D$ be a holomorphic function of the unit disk $\D=\{z\in \C: |z|<1\}$. The \textit{iterates} of $\phi$ are the $n$-fold compositions $\phi_n:=\phi\circ\phi\circ\dots\circ\phi$, $n\in\N$. We also write $\phi_0=\textup{id}_{\D}$. The theory of iteration, one of the main branches of holomorphic dynamics, studies the asymptotic behaviour of the sequence $\{\phi_n\}$. In this work we focus on self-maps that have no fixed points in $\D$, called \emph{non-ellitpic}. For such a non-elliptic $\phi$, the Denjoy--Wolff theorem implies the existence of a point $\tau\in\partial\D$, the \emph{Denjoy--Wolff point of $\phi$}, such that $\phi_n$ converges to $\tau$ locally uniformly in $\D$, as $n\to+\infty$. Moreover, the non-tangential limit $\angle\lim_{z\to\tau}\phi'(z)$ exists and lies in $(0,1]$. If this limit is $1$, $\phi$ is called \emph{parabolic}. Otherwise it is called \emph{hyperbolic}. Determining \emph{the type} of $\phi$ (i.e. whether it is hyperbolic or parabolic) is important when studying its dynamical behaviour, as it can affect the properties of \emph{the orbits} $\{\phi_n(z)\}$ of $\phi$ such as the angle or the rate of convergence to the Denjoy--Wolff point (see, for example, \cite{Bracci-Poggi, CZ, slope} and references therein). The main results of the theory, along with detailed references to the original contributions, are presented in the recent monograph of Abate \cite{Abate}. 

A striking result states that the action of a non-elliptic self-map of the disc can be understood as the action of a translation on an appropriate domain. More specifically, given a non-elliptic $\phi$, we can find a holomorphic mapping $h:\D\to\C$ that satisfies the Abel equation
\begin{equation}\label{eq:koenigs}
	h(\phi(z))=h(z)+1, \quad \text{for all } z\in\D.
\end{equation}
In general, the function $h$ is not unique and in fact two functions $h_1,h_2$ satisfying \eqref{eq:koenigs} may exhibit drastically different behaviour. The construction of such an $h$ is the product of the work of Valiron \cite{Valiron}, Baker and Pommerenke \cite{Baker-Pommerenke} and Pommerenke \cite{Pommerenke-iteration} (see also \cite{CDMP} for a unified approach). An alternative construction was provided by Cowen \cite{Cowen} and later generalized to higher dimensions by Arosio and Bracci \cite{Arosio-Bracci}. See \cite[p. 190, 191]{Abate} for an in-depth history of the subject. 

Observe that if $h$ satisfies \eqref{eq:koenigs}, then the domain $\Omega:=h(\D)$ satisfies $\Omega+1\subset\Omega$, where $\Omega+1=\{w+1\colon w\in\Omega\}$. Any domain $\Omega\subset\C$ with this property will be  called a \textit{Koenigs-type domain}. Thus, the \emph{linearisation} of a non-elliptic $\phi$ is the process of finding a Koenigs-type domain where, for any $z\in\D$, the orbit $\{\phi_n(z)\}$ can be seen as a sequence of translates $\{w+n\}$. Also, the type of $\phi$ is encoded in the Euclidean geometry of the Koenigs-type domain. For example, if $\phi$ is hyperbolic, then we can always find a linearising Koenigs-type domain for $\phi$ that is contained in a horizontal strip (see \cite[Section 4.5]{Abate}). 

Contreras, D\'{i}az-Madrigal and Pommerenke  \cite{zoo}, based on earlier work of Bonfert-Taylor \cite{Bonfert}, considered the inverse problem: the construction of a holomorphic function $\phi:\D\to\D$ from a given Koenigs-type domain $\Omega$. We proceed to describe this construction in detail as this inverse approach is the main subject of the present article. Suppose that $\Omega\subsetneq\C$ is a Koenigs-type domain. 
Without essential loss of generality, we assume that $0\in\Omega$. The condition $\Omega+1\subset\Omega$ guarantees that  $\C\setminus\Omega$ is an infinite set. Let  $p:\D\to \Omega$ be the unique universal covering map with $p(0)=0$ and $p'(0)>0$.  The theory of covering maps then tells  us (see \cite[Theorem 8.1]{zoo}) that for each $z_1\in p^{-1}(\{1\})$, there exists a unique holomorphic function $\phi\colon \D\to\D$ with $\phi(0)=z_1$ and
\begin{equation}\label{eq:koenigs with universal covering map}
	p(\phi(z))=p(z)+1, \quad\text{for all } z\in\D.
\end{equation}

Thus, $\phi$ is a lift of the translation $w\mapsto w+1$. Note that since the translation does not have any fixed points in $\Omega$, its lift $\phi$ is non-elliptic. Also, if $\Omega$ is simply connected, then $p$ is a Riemann map and $\phi(z)=p^{-1}(p(z)+1)$, for $z\in\D$, which implies that $\phi$ is univalent. In fact, every univalent non-elliptic self-map of $\D$ can be written in this form (see \cite[Theorem 1.1]{Arosio-Bracci}) and so the class of all functions $\phi$ constructed with the method described above contains the class of univalent self-maps of $\D$ without fixed points.

The above idea can be a valuable tool in constructing examples of bounded holomorphic functions with interesting properties, and in the study of their dynamical behaviour. In the present work, we will focus on the following topics:

\subsection{Hyperbolic or parabolic?}
Based on the geometry of the domain $\Omega$, how can we determine the type of $\phi$? This problem was posed in \cite[p. 83]{zoo} and its solution will be given in Theorem  \ref{TH:PARABOLICITY} below. 

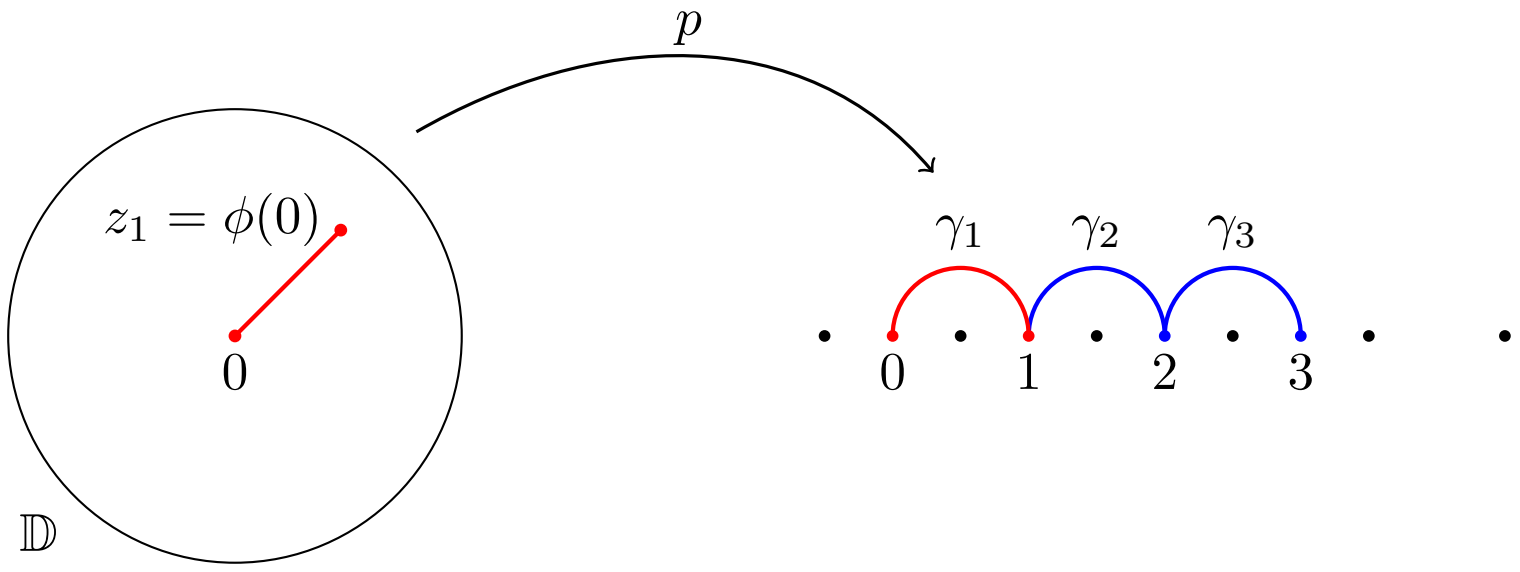
\begin{figure}[ht]
\begin{tikzpicture}

\begin{scope}[xshift=-3.2cm]
\draw (0,0) circle (1.5);
\node at (-1.3,-1.3) {$\D$};
\draw [fill=red, red] (0,0) circle (1pt) node[below, black] {0};
\draw [fill=red, red] (0.7,0.7) circle (1pt) node[left, black, yshift=2pt] {$z_1=\phi(0)$};

\draw[thick,red] (0,0) -- (0.7,0.7);
\end{scope}

\begin{scope}[xshift=2.5cm, scale=0.9]

\draw [fill=black] (-2,0) circle (1pt);
\draw [fill=black] (-1,0) circle (1pt);
\draw [fill=black] (0,0) circle (1pt);
\draw [fill=black] (1,0) circle (1pt);
\draw [fill=black] (2,0) circle (1pt);
\draw [fill=black] (3,0) circle (1pt);

\draw [blue, thick, line cap=round](-.5,0) arc (180:0:0.5);
\draw [fill=blue, blue] (.5, 0) circle (1pt) node[below, black] {2};
\node[above] at (0,0.5) {$\gamma_2$};

\draw [fill=red, red] (-1.5, 0) circle (1pt) node[below, black] {0};
\draw [fill=red, red] (-.5, 0) circle (1pt) node[below, black] {1};

\draw [red, thick, line cap=round](-1.5,0) arc (180:0:0.5);
\node[above] at (-1,0.5) {$\gamma_1$};

\draw [blue, thick, line cap=round](.5,0) arc (180:0:0.5);
\draw [fill=blue, blue] (1.5, 0) circle (1pt) node[below, black] {3};
\node[above] at (1,.5) {$\gamma_3$};

\draw[->,semithick] (-5, 1.5) to [out=30,in=130] (-1.2,1.2);
\node[above] at (-3,2) {$p$};
\end{scope}

\end{tikzpicture}
\pdftooltip{}{The construction of the curves $\gamma_n$ for a specific Koenigs-type domain obtained by removing a sequence from $\C$.}
\caption{The construction of the curves $\gamma_n$ for the Koenigs-type domain $\Omega=\C\setminus\left\{\tfrac{1}{2}+k\colon k\in\mathbb{Z}\right\}$.}
\label{fig:construction of gamma1} 
\end{figure}

To describe our characterization of the type of $\phi$, let $z_1$ be the preimage of 1 under $p$ used in the construction of $\phi$.
Let $[0,z_1]$ denote the Euclidean line segment in $\D$ joining 0 to $z_1$, and let $\gamma_1\colon[0,1]\to\Omega$ be the image of this line segment under $p$. We also define the curves  $\gamma_n(t):=\gamma_1(t)+n-1$, $n\in\N$, which are simply translations of the curve $\gamma_1$ to the right. Since $\Omega$ is a Koenigs-type domain, each $\gamma_n$ lies in $\Omega$. See Figure \ref{fig:construction of gamma1}. Also consider the concatenation $\gamma:=\gamma_1\dotplus \gamma_2\dotplus \cdots$ (see Section \ref{subsec:notation} for the definition). A thorough description of the construction of $\gamma$ can be found in Section \ref{sec:parabolicity}.

Note that the curve $\gamma$ is uniquely determined by the curve $\gamma_1$, which in turn is uniquely determined by the point $z_1$, up to homotopy. Therefore, $\gamma$ is uniquely determined by the preimage $z_1$, up to homotopy of curves in $\Omega$ joining 0 to $\infty$ (see Remark \ref{rem:uniqueness of gamma} for more information). In fact, the choice of $z_1$ is actually a choice of a homotopy class of curves in $\Omega$ joining $0$ to $1$, and so the construction of $\phi$ and $\gamma$ depends solely on such a homotopy class. From now on, we will say that $\phi$ \emph{is associated with the configuration} $(\Omega,\gamma)$. 

The curve $\gamma$ lands at the point $\infty$ in $\widehat{\C}$, in the spherical metric. The behaviour of the universal covering $p$ along such curves is crucial to our analysis and was thoroughly investigated by Ferreira and Jove in \cite{FJ}. Following \cite[Section 5]{FJ}, we say that two curves $\eta_1,\eta_2$ in $\Omega$ that land at $\infty$ are $\Omega$-\emph{equivalent} if one can be continuously deformed to the other in $\Omega$ by a homotopy that only fixes the point $\infty$ (see Definition \ref{def:equivalent curves} for a precise statement).

Finally, we define a \textit{wide horizontal corridor} $A$ to be a domain satisfying $A+t\subset A$, for all $t\geq0$, where $A+t=\{z+t\colon z\in A\}$, and such that $\{\mathrm{Im} z\colon z\in A\}$ is unbounded.

\begin{theorem}\label{TH:PARABOLICITY}
Let  $\phi:\D\to\D$ be the holomorphic function associated with the configuration $(\Omega,\gamma)$. The function $\phi$ is parabolic if and only if
\begin{enumerate}
\item $\Omega$ contains a wide horizontal corridor $A$, and
\item for some $a\in A$,  the half-line $\{a+t\colon t\geq0\}$ is $\Omega$-equivalent to $\gamma$.
\end{enumerate}
\end{theorem}

\begin{figure}[ht]

\begin{tikzpicture}[scale=0.75]
\begin{scope}[xshift=-4.5cm]
\draw [fill=black] (-3,0) circle (1pt);
\draw [fill=black] (-2,0) circle (1pt);
\draw [fill=black] (-1,0) circle (1pt);
\draw [fill=black] (0,0) circle (1pt);
\draw [fill=black] (1,0) circle (1pt);
\draw [fill=black] (2,0) circle (1pt);
\draw [fill=black] (3,0) circle (1pt);

\draw [fill=red, red] (-1.5, 0) circle (1pt) node[below, black] {0};
\draw [red, thick, line cap=round](-1.5,0) arc (180:0:0.5);
\draw [fill=red, red] (-.5, 0) circle (1pt) node[below, black] {1};
\draw [red, thick, line cap=round](-.5,0) arc (180:0:0.5);
\draw [fill=red, red] (.5, 0) circle (1pt) node[below, black] {2};
\draw [red, thick, line cap=round](.5,0) arc (180:0:0.5);
\draw [fill=red, red] (1.5, 0) circle (1pt) node[below, black] {3};
\draw [red, thick, line cap=round](1.5,0) arc (180:0:0.5);
\draw [fill=red, red] (2.5, 0) circle (1pt) node[below, black] {4};
\draw [red, thick, line cap=round](2.5,0) arc (180:110:0.5);
\node[above, red] at (1,0.5) {$\gamma$};
\end{scope}

\begin{scope}[yshift=2.5cm, xshift=-4.5cm]
\draw [black,semithick] plot [smooth] coordinates {(-2,1) (-1, 1.3) (0,1.5) (1,1.7) (2,1.9) (3,2)};
\draw [black,semithick] plot [smooth] coordinates {(-2,-1) (-2.5,-.5) (-2.5,.5) (-2,1)};
\draw [black,semithick] plot [smooth] coordinates {(-2,-1) (-1, -1.2) (0,-1.2) (1,-1.2) (2,-1.2) (3,-1.2)};
\fill [gray!20] plot [smooth] coordinates {(-2,1) (-1, 1.3) (0,1.5) (1,1.7) (2,1.9) (3,2)} -- (3,-1.2) -- plot [smooth] coordinates {(3,-1.2) (2,-1.2) (1,-1.2) (0,-1.2) (-1,-1.2) (-2,-1)} -- plot [smooth] coordinates {(-2,-1) (-2.5,-.5) (-2.5,.5) (-2,1)};

\node[left] at (-2.1,1) {$A$};

\draw [fill=blue, blue] (-1.5, 0) circle (1pt) node[above] {$a$};
\draw [thick, blue] (-1.5, 0) -- (3, 0);
\end{scope}

\begin{scope}[xshift=4.5cm]
\draw [fill=black] (-3,0) circle (1pt);
\draw [fill=black] (-2,0) circle (1pt);
\draw [fill=black] (-1,0) circle (1pt);
\draw [fill=black] (0,0) circle (1pt);
\draw [fill=black] (1,0) circle (1pt);
\draw [fill=black] (2,0) circle (1pt);
\draw [fill=black] (3,0) circle (1pt);

\draw [fill=red, red] (-1.5, 0) circle (1pt) node[below, black] {0};
\draw [fill=red, red] (-.5, 0) circle (1pt) node[below, black] {1};
\draw [fill=red, red] (.5, 0) circle (1pt) node[below, black] {2};
\draw [fill=red, red] (1.5, 0) circle (1pt) node[below, black] {3};
\draw [fill=red, red] (2.5, 0) circle (1pt) node[below, black] {4};

\draw[rounded corners=.7pt, thick, red, join=round] plot [smooth] coordinates {(-1.5,0) (-1.25,-.25) (-0.75,0) (-1,0.2) (-1.25,0) (-.75,-.25) (-0.5,0) };
\draw[rounded corners=.7pt, thick, red, join=round] plot [smooth] coordinates {(-0.5,0) (-.25,-.25) (0.25,0) (0,0.2) (-.25,0) (.25,-.25) (0.5,0) };
\draw[rounded corners=.7pt, thick, red, join=round] plot [smooth] coordinates {(0.5,0) (0.75,-.25) (1.25,0) (1,0.2) (0.75,0) (1.25,-.25) (1.5,0) };
\draw[rounded corners=.7pt, thick, red, join=round] plot [smooth] coordinates {(1.5,0) (1.75,-.25) (2.25,0) (2,0.2) (1.75,0) (2.25,-.25) (2.5,0) };
\draw[rounded corners=.7pt, thick, red, join=round] plot [smooth] coordinates {(2.5,0) (2.75,-.25) (3.25,0) (3,0.2) (2.75,0) (3.25,-.25) };

\node[red] at (2,0.5) {$\gamma$};
\end{scope}

\begin{scope}[yshift=2.5cm, xshift=4.5cm]
\draw [black,semithick] plot [smooth] coordinates {(-2,1) (-1, 1.3) (0,1.5) (1,1.7) (2,1.9) (3,2)};
\draw [black,semithick] plot [smooth] coordinates {(-2,-1) (-2.5,-.5) (-2.5,.5) (-2,1)};
\draw [black,semithick] plot [smooth] coordinates {(-2,-1) (-1, -1.2) (0,-1.2) (1,-1.2) (2,-1.2) (3,-1.2)};
\fill [gray!20] plot [smooth] coordinates {(-2,1) (-1, 1.3) (0,1.5) (1,1.7) (2,1.9) (3,2)} -- (3,-1.2) -- plot [smooth] coordinates {(3,-1.2) (2,-1.2) (1,-1.2) (0,-1.2) (-1,-1.2) (-2,-1)} -- plot [smooth] coordinates {(-2,-1) (-2.5,-.5) (-2.5,.5) (-2,1)};

\node[left] at (-2.1,1) {$A$};

\end{scope}

\end{tikzpicture}
\pdftooltip{}{An application of Theorem \ref{TH:PARABOLICITY} to a domain $\Omega$ obtained by removing a sequence from $\C$. $\Omega$ contains a wide horizontal corridor $A$. On the left-hand side, $\gamma$ is $\Omega$-equivalent to a half-line and so the function $\phi$ associated with the configuration $(\Omega,\gamma)$ is parabolic. On the right-hand side, $\phi$ is hyperbolic since $\gamma$ cannot be equivalent to any half-line.}
\caption{An application of Theorem \ref{TH:PARABOLICITY} to the domain $\Omega=\C\setminus\left\{\tfrac{1}{2}+k\colon k\in\mathbb{Z}\right\}$, which contains a wide horizontal corridor $A$. On the left-hand side, $\gamma$ is $\Omega$-equivalent to a half-line and so the function $\phi$ associated with the configuration $(\Omega,\gamma)$ is parabolic. On the right-hand side, $\phi$ is hyperbolic since $\gamma$ cannot be equivalent to any half-line.}
\label{fig:application of main theorem}
\end{figure}
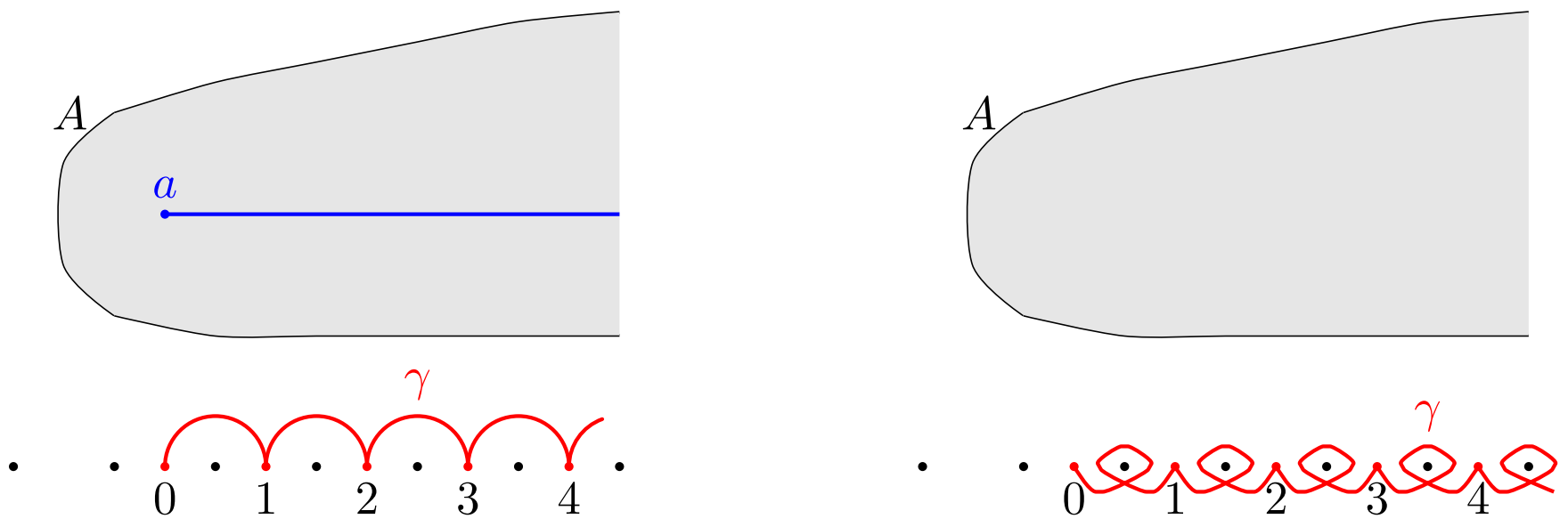

It is evident that although the Euclidean shape of $\Omega$ plays an important role, it alone is not enough to determine the type of $\phi$. One has to also consider the choice of the preimage $z_1$ (or, equivalently, the curve $\gamma$, or the corresponding  homotopy class of curves of $\Omega$ joining 0 to 1). See Figure \ref{fig:application of main theorem} for an example.

As an immediate corollary of Theorem \ref{TH:PARABOLICITY},  we obtain a simple necessary condition for $\phi$ to be hyperbolic.

\begin{cor}
Let  $\phi\colon\D\to\D$ be the holomorphic function associated with the configuration $(\Omega,\gamma)$. If $\Omega$ is contained in a horizontal strip, then $\phi$  is hyperbolic.
\end{cor}

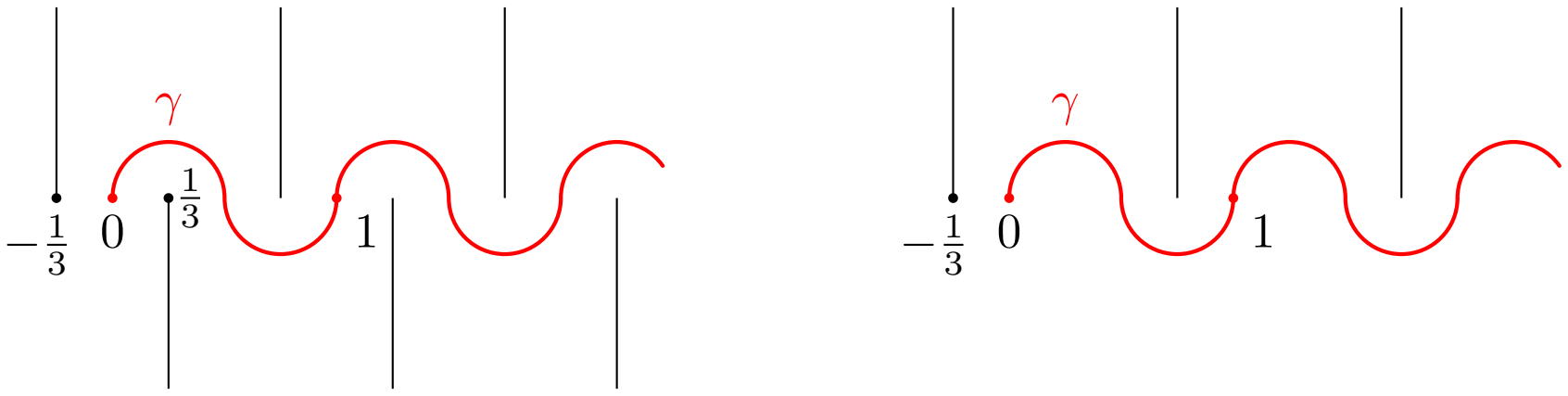
\begin{figure}[ht]
\begin{tikzpicture}[scale=.8]
\begin{scope}[xshift=-4cm]
\draw (-1,1.7) -- (-1,0);
\draw (0,-1.7) -- (0,0);
\draw (1,1.7) -- (1,0);
\draw (2,-1.7) -- (2,0);
\draw (3,1.7) -- (3,0);
\draw (4,-1.7) -- (4,0);
\draw [fill=black] (-1, 0) circle (1pt) node[below, xshift=-3.8pt] {$-\frac{1}{3}$};
\draw [fill=black] (0, 0) circle (1pt) node[right, xshift=-2.3pt] {$\frac{1}{3}$};

\draw[red, thick, line cap= round, join =round](-.5,0) arc (180:0:0.5) -- (.5,0) arc (180:360:0.5);
\draw [fill=red, red] (-0.5, 0) circle (1pt) node[below, black] {0};
\draw [fill=red, red] (1.5, 0) circle (1pt) node[below right, black] {1};

\draw[red, thick, line cap= round, join =round](1.5,0) arc (180:0:0.5) -- (2.5,0) arc (180:360:0.5) -- (3.5,0) arc (180:35:0.5);
\node[above, red] at (0,0.5) {$\gamma$};
\end{scope}

\begin{scope}[xshift=4cm]
\draw (-1,1.7) -- (-1,0);
\draw (1,1.7) -- (1,0);
\draw (3,1.7) -- (3,0);
\draw [fill=black] (-1, 0) circle (1pt) node[below, xshift=-3.8pt] {$-\frac{1}{3}$};

\draw[red, thick, line cap= round, join =round](-.5,0) arc (180:0:0.5) -- (.5,0) arc (180:360:0.5);
\draw [fill=red, red] (-0.5, 0) circle (1pt) node[below, black] {0};
\draw [fill=red, red] (1.5, 0) circle (1pt) node[below right, black] {1};

\draw[red, thick, line cap= round, join =round](1.5,0) arc (180:0:0.5) -- (2.5,0) arc (180:360:0.5) -- (3.5,0) arc (180:35:0.5);
\node[above, red] at (0,0.5) {$\gamma$};
\end{scope}
\end{tikzpicture}
\pdftooltip{}{Examples for a simply connected Koenigs-type domain $\Omega$. On the left-hand side, $\Omega$ is obtained by removing two sets of unbounded vertical half-lines from $\C$. The function $\phi$ associated with the configuration $(\Omega,\gamma)$ is hyperbolic in this case, since $\Omega$ does not contain any wide horizontal corridor. The domain on the right-hand side is similar, but with the lower vertical boundary half-lines omitted, which makes $\phi$ parabolic.}
\caption{Examples for a simply connected Koenigs-type domain $\Omega$. On the left-hand side, $\Omega$ is obtained by removing two sets of unbounded vertical half-lines from $\C$. The function $\phi$ associated with the configuration $(\Omega,\gamma)$ is hyperbolic in this case, since $\Omega$ does not contain any wide horizontal corridor. The domain on the right-hand side is similar, but with the lower vertical boundary half-lines omitted, which makes $\phi$ parabolic.}
\label{fig:simply connected example}
\end{figure}

Moreover, in the special case where $\Omega$ is simply connected, if a half-line $\{a+t\colon t\geq0\}$ is contained in $\Omega$ then it is $\Omega$-equivalent to $\gamma$, as both curves define the same prime end of $\Omega$. So, Theorem \ref{TH:PARABOLICITY} takes the following simpler form, which can be thought of as an extension of a classical result concerning holomorphic semigroups to any univalent self-map of $\D$ (see \cite[Theorem 9.3.5]{BCDM-Book}). See Figure \ref{fig:simply connected example} for an example.

\begin{cor}\label{cor:theorem 1 for simply connected}
	Suppose that $\Omega\subsetneq\C$ is a simply connected Koenigs-type domain and $p\colon\D\to\Omega$ is a Riemann map. The function $\phi(z)=p^{-1}(p(z)+1)$ is parabolic if and only if $\Omega$ contains a wide horizontal corridor. 
\end{cor}

\medskip

\subsection{Inner or non-inner?} In addition to the type of $\phi$, there is another classical classification of holomorphic self maps $\phi$ of $\D$; the distinction between inner and non-inner functions. We recall that $\phi$ is called \emph{inner} when it has non-tangential limits of modulus one at Lebesgue-almost every point of $\partial\D$. Otherwise it is called \emph{non-inner}.
This classification plays an important role in many aspects of the complex analysis on $\D$ including the theory of iteration. A pertinent classical work is \cite{DM}; see also \cite{BCD}, \cite{NSG} for recent contributions.

In our setting a natural question is the following: Based on the geometry of the domain $\Omega$, how can we determine whether $\phi$ is inner?
We will give a potential-theoretic characterization that involves the notion of harmonic measure. We use the standard notation $\omega(z,B,\Omega)$ for the harmonic measure of a  Borel set $B\subset\partial\Omega$ evaluated at $z\in\Omega$, as well as the notion of regular points for the Dirichlet problem on $\Omega$ (see Section \ref{sec:innerness} for more information).
\begin{theorem}\label{th:inner} Let  $\phi:\D\to\D$ be the holomorphic function associated with the configuration $(\Omega,\gamma)$.
	 The following are equivalent:
	\begin{enumerate}
		\item The function $\phi$ is non-inner;
		\item There exists a Borel set $B\subset\partial\Omega$ such that $B+1\subset \Omega$ and $\omega(0,B,\Omega)>0$;
		\item There exists a point $\xi\in\partial\Omega$, regular for the Dirichlet problem on $\Omega$, such that $\xi+1\in\Omega$.
	\end{enumerate}
\end{theorem}

\begin{figure}[ht]
\begin{tikzpicture}
\begin{scope}[xshift=-3.8cm]
\draw (-2,0)--(2,0);
\draw [fill=black] (1, 0) circle (1pt) node[below] {$-i$};
\draw [fill=black] (1, 1) circle (1pt) node[below] {$0$};
\draw [fill=black] (0, 1) circle (1pt) node[below] {$-1$};
\draw [fill=black] (-1, 1) circle (1pt) node[below] {$-2$};
\draw [fill=black] (-2, 1) circle (1pt);
\end{scope}

\begin{scope}[xshift=3.8cm]
\draw (-2,0)--(2,0);
\draw [fill=black] (1, 0) circle (1pt) node[below] {$-i$};
\draw [fill=black] (1, 1) circle (1pt) node[below] {$0$};
\draw [fill=black] (0, 1) circle (1pt) node[below] {$-1$};
\draw (-2,1)--(0,1);
\end{scope}
\end{tikzpicture}
\pdftooltip{}{The Koenigs-type domain on the left-hand side is obtained by removing the sequence $\{-n\}_{n\in\N}$ from the half-plane $\{z\in\C\colon \Im z>-1\}$. Any lift of the translation $z\mapsto z+1$ will be inner in this case. For the domain on the right-hand side, we remove a slit from the same half-plane, in which case any lift will be non-inner.}
\caption{The Koenigs-type domain on the left-hand side is obtained by removing the sequence $\{-n\}_{n\in\N}$ from the half-plane $\{z\in\C\colon \Im z>-1\}$. Any lift of the translation $z\mapsto z+1$ will be inner in this case. For the domain on the right-hand side, we remove a slit from the same half-plane, in which case any lift will be non-inner.}
\label{fig:Inner}
\end{figure}
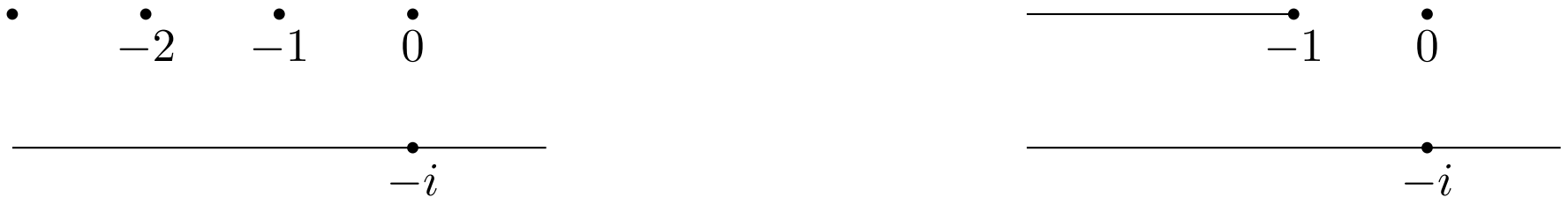

An immediate consequence is that if  the boundary of $\Omega$ has zero logarithmic capacity, the function $\phi$ is inner. So we recover the second part of \cite[Theorem 8.1]{zoo}. Theorem \ref{th:inner} formalises the intuitive idea that $\phi$ is non-inner exactly when it maps large parts of $\partial\D$ inside $\D$, through the lens of $\Omega$. It is worth mentioning that the innerness of $\phi$ is independent of the choice of the curve $\gamma$ defining $\phi$ (see Figure \ref{fig:Inner} and Remark \ref{rem:differences between type and innerness}).

\subsection{Backward dynamics}
Our next endeavour is to analyse the backward dynamics of the function $\phi$ associated with the configuration $(\Omega,\gamma)$. A sequence $\{z_n\}\subset\D$ is said to be a \textit{backward iteration sequence} for $\phi$ if $\phi(z_{n+1})=z_n$, for all $n\in\N\cup\{0\}$. The point $z_0$ is called the \emph{starting point} of the sequence. If, in addition, $\sup_{n\in\N}d_{\D}(z_n,z_{n+1})<+\infty$, where $d_{\D}$ denotes the hyperbolic distance in the unit disc, we say that the backward iteration sequence $\{z_n\}$ is of \textit{bounded step}. The study of backward iteration sequences was initiated by Poggi-Corradini \cite{Poggi} in 2000 (see also \cite{Bracci, Poggi2}).

The connection between backward dynamics and the linearisation has been thoroughly studied in the case of holomorphic semigroups (see \cite[Chapter 13]{BCDM-Book}), but is less explored for the general case of a non-elliptic self-map of $\D$. Our goal is to examine the existence of backward iteration sequences for $\phi$ and determine which of them have bounded step, based on the Euclidean geometry of the Koenigs-type domain $\Omega$. 

Note that since $\phi$ and $p$ satisfy \eqref{eq:koenigs with universal covering map}, a backward iteration sequence $\{z_n\}$ for $\phi$ satisfies 
\[
p(z_n)=p(z_0)-n, \quad \text{for all }n\in\N.
\]
Therefore, a necessary condition for the existence of a backward iteration sequence for $\phi$ is for the domain $\Omega$ to contain a sequence $\{w-n\}$, for some $w\in\Omega$. This condition, however, is not sufficient by itself (see Example \ref{ex:backward orbits for different gamma1}). In Section \ref{sec:backward} we are going to prove the following, where $\ell(\delta)$ is the Euclidean length of a rectifiable curve $\delta$:

\begin{theorem}\label{th:BIS simple version}
Let $\phi$ be associated with the configuration $(\Omega,\gamma)$. The point $0\in\D$ is the starting point of a backward iteration sequence for $\phi$ if and only if there exist curves $\delta_n\colon[0,1]\to\Omega$, for $n\in\N\cup\{0\}$, with $\delta_n(0)=-n$ and $\delta_n(1)=-n-1$, such that for each $n\in\N$, $\delta_n+1$ is homotopic to $\delta_{n-1}$ in $\Omega$ and $\delta_0$ is homotopic to $\gamma_1$.\\
If the above condition holds, then the backward iteration sequence for $\phi$ with starting point $0$ has bounded step if and only if there exist constants $c,M>0$ such that for all $t\in[0,1]$ and any $n\in\N$, $\mathrm{dist}(\delta_n(t),\partial\Omega)\geq c$ and $\ell(\delta_n)\leq M$.
\end{theorem}
We state this result only for a backward iteration sequence starting from 0, for simplicity. In fact, Theorem \ref{th:BIS simple version} is a special case of Theorem \ref{thm:BISBS} where we completely characterize the existence of backward iterated sequences and whether they have bounded step using homotopy classes and distances from the boundary of $\Omega$. 

Since the class of functions studied in this article contains all non-elliptic univalent self-maps of $\D$, Theorem \ref{thm:BISBS} provides a complete picture of the backward iteration sequences in this setting. In particular, our techniques allow us to prove a conjecture of Poggi-Corradini regarding backward sequences of univalent non-elliptic maps. 

To formally state this conjecture, let us first say that a backward iteration sequence for $\phi$ converging to the Denjoy--Wolff point $\tau\in\partial\D$ of $\phi$ is said to have \textit{non-zero height} if it is contained in a horodisc based at $\tau$ (i.e. a disc internally tangent to $\partial\D$ at $\tau$). Otherwise, if it escapes every horodisc, we say that it has \textit{zero height}. See Section \ref{sec:backward} for the precise definition. Thus, a backward iteration sequence of zero height approaches the Denjoy--Wolff point in a very strong tangential manner. In \cite[Question 1.15]{Poggi} Poggi-Corradini conjectured that for univalent non-elliptic maps, backward iteration sequences of bounded step with zero and non-zero height should not coexist. Our next result proves this statement.

\begin{theorem}\label{th:poggi conjecture}
Let $\phi\colon\D\to\D$ be a univalent non-elliptic map, with Denjoy--Wolff point $\tau\in\partial\D$. If $\phi$ has a backward iteration sequence of bounded step converging to $\tau$ with non-zero height, then any other such backward iteration sequence will also have non-zero height. 
\end{theorem}

\subsection{Blaschke orbits} 

Finally, in Section \ref{sect:Blaschke} we disprove a conjecture found in \cite[p. 67]{zoo} (and repeated in \cite[p. 260]{Abate}), regarding Blaschke orbits of holomorphic functions. Let us first say that a parabolic self-map of $\D$, say $\phi$, is of \emph{positive hyperbolic step} if the sequence $\{d_\D(\phi_{n+1}(z),\phi_n(z))\}$ is bounded away from zero, for some $z\in\D$. Otherwise, we say that $\phi$ is of \emph{zero hyperbolic step} (see also Subsection \ref{subsect:iteration}). An orbit $\{\phi_n(z)\}$ of $\phi$ is called a \emph{Blaschke orbit} if the sequence $\{1-\lvert \phi_n(z)\rvert\}$ is summable. 

By a result of Cowen \cite[Theorem 4.9]{Cowen2} (see also \cite[Section 2]{zoo}), we know that if $\phi$ is parabolic of positive hyperbolic step then every orbit of $\phi$ is Blaschke and converges tangentially to the Denjoy--Wolff point $\tau\in\partial\D$. Contreras, D\'iaz-Madrigal and Pommerenke in \cite[p. 67]{zoo} conjecture that the converse should also hold: 
		
		\begin{conj}\label{conj:CDMP}
		If $\phi$ has a Blaschke orbit converging tangentially to $\tau$, then $\phi$ is parabolic of positive hyperbolic step.
		\end{conj}
We will provide a counter-example to Conjecture \ref{conj:CDMP}, by constructing an appropriate Koenigs-type domain $\Omega$ for which the map $\phi$ associated with the configuration $(\Omega,\gamma)$ is parabolic of zero hyperbolic step and whose orbits are Blaschke.

\section{Preliminaries}\label{sec:preliminaries}

\subsection{Curves}\label{subsec:notation}

Given any two curves $\eta_1,\eta_2\vcentcolon[0,1]\to\C$ with $\eta_1(1)=\eta_2(0)$, we use $\eta_1\dotplus\eta_2$ to denote the concatenation of $\eta_1$ with $\eta_2$. That is, $\eta_1\dotplus\eta_2\vcentcolon[0,2]\to\C$ with 
\begin{equation*}
	\eta_1\dotplus\eta_2(t)=
	\begin{cases}
		\eta_1(t), \qquad\hspace{0.27cm} t\in[0,1],\\
		\eta_2(t-1), \quad t\in[1,2].
	\end{cases}
\end{equation*} 
This definition extends naturally to any finite, or even infinite, number of curves with consecutive endpoints. 

The trace of a curve $\eta\colon I\to\C$, where $I$ is a real interval, will be denoted by $[\eta]\vcentcolon=\eta(I)$.

\begin{definition}
We say that a curve $\eta\colon[0,+\infty)\to\C$ \emph{lands} at $\zeta\in\widehat{\C}$, if $\eta(t)\to\zeta$, as $t\to+\infty$, in the spherical metric of $\widehat{\C}$.
\end{definition}

We say that the curves $\eta_1,\eta_2\colon[0,1]\to\Omega$ with $\eta_1(0)=\eta_2(0)=a$ and $\eta_1(1)=\eta_2(1)=b$ are \emph{homotopic} in the domain $\Omega\subset\C$ if there exists a continuous function $H\colon[0,1]\times[0,1]\to\Omega$ with the following properties
\begin{enumerate}
\item $H(s,0)=a$ and $H(s,1)=b$, for all $s\in[0,1]$,
\item $H(0,t)=\eta_1(t)$ and $H(1,t)=\eta_2(t)$, for all $t\in[0,1]$.
\end{enumerate}

It will be convenient for us to extend the definition of homotopy to curves landing at a boundary point. That is, two curves $\eta_1,\eta_2\colon[0,+\infty)\to\Omega$ that land at $\zeta\in\widehat{\C}$ and satisfy $\eta_1(0)=\eta_2(0)=a$ are \emph{homotopic in $\Omega$} if there exists a continuous function $H\colon[0,1]\times[0,+\infty)\to\Omega$ with the following properties
\begin{enumerate}
\item for all $s\in[0,1]$ we have $H(s,0)=a$ and $\lim_{t\to+\infty}H(s,t)=\zeta$ in the spherical metric,
\item $H(0,t)=\eta_1(t)$ and $H(1,t)=\eta_2(t)$, for all $t\in[0,+\infty)$.
\end{enumerate}

If $\eta\colon I\to\C$ is a rectifiable, piecewise $C^1$ curve, for some interval $I\subset\R$, we denote the Euclidean length of $\eta$ by
\begin{equation}\label{eq:Euclidean length of curve}
\ell(\eta)\vcentcolon=\int_I\lvert \eta'(t)\rvert dt.
\end{equation}

\subsection{Hyperbolic geometry in the unit disc}
The \emph{hyperbolic distance} in the unit disc $\D$ is defined as 
\begin{equation}\label{eq:hyperbolic distance in D}
d_\D(z,w)=\frac{1}{2}\log \frac{\lvert 1-\overline{z}w\rvert + \lvert z-w\rvert}{\lvert 1-\overline{z}w\rvert - \lvert z-w\rvert}, \quad z,w\in\D.
\end{equation}
This distance is induced by the Riemannian metric
\[
\lambda_\D(z)\lvert dz \rvert =\frac{\lvert dz \rvert}{1-\lvert z \rvert^2}, \quad z\in\D.
\]
The \emph{hyperbolic length} of a piecewise $C^1$ curve $\eta\colon I\to\D$, where $I$ is a real interval, is defined as 
\begin{equation}\label{eq:hyperbolic length in D}
\ell_\D(\eta)=\int_\eta\lambda_\D(z)\lvert dz\rvert.
\end{equation}

The orientation preserving isometries of the hyperbolic distance are exactly the M\"obius transformations that map $\D$ onto itself, which we will call \emph{automorphisms of $\D$}. By the Schwarz--Pick lemma, any other holomorphic function $f\colon \D\to \D$ contracts hyperbolic distances, in the sense that
\begin{equation}\label{eq:schwarz-pick}
d_\D(f(z),f(w))\leq d_\D(z,w), \quad \text{for all}\ z,w\in\D.
\end{equation}

The geodesics of the hyperbolic distance are the radii of $\D$, along with circular arcs perpendicular to the unit circle. So, for each pair of distinct points $z,w$, there exists a unique hyperbolic geodesic of $\D$ joining $z$ to $w$.

\subsection{Iteration theory in the unit disc}\label{subsect:iteration}

With the basic definitions of iteration theory laid out in the Introduction, we start this subsection by providing a characterization of hyperbolic and parabolic maps in terms of their \emph{divergence rate} (see \cite[Definition 4.6.5 and Proposition 4.6.6.]{Abate}). 

\begin{prop}\label{prop:divergence rate characterization}
Let $f$ be a non-elliptic holomorphic self-map of $\D$, and set 
\[
c(f)\vcentcolon=\lim_{n\to+\infty}\frac{d_\D(0,f_n(0))}{n}.
\]
If $c(f)=0$, then $f$ is parabolic. If $c(f)>0$, then $f$ is hyperbolic.
\end{prop}

Another important tool in the analysis of non-elliptic maps is the \emph{hyperbolic step}, which is the real number
\begin{equation}\label{eq:hyperbolic step}
s_f(z_0)\vcentcolon= \lim_{n\to+\infty}d_\D(f_{n+1}(z_0),f_n(z_0)), \quad \text{for }z_0\in\D. 
\end{equation}
The limit exists for any $z_0\in\D$ because the sequence is decreasing, by the Schwarz--Pick lemma. The next result is \cite[Corollary 4.6.9]{Abate}.

\begin{prop}\label{prop:hyperbolic step characterization}
Let $f$ be a non-elliptic holomorphic self-map of $\D$ which is not an automorphism.  If $\inf_{z\in\D}s_f(z)=0$ then $f$ is parabolic, while if $\inf_{z\in\D}s_f(z)>0$ then $f$ is hyperbolic.
\end{prop} 

As mentioned in the Introduction, a parabolic self-map of $\D$ is said to be of \emph{zero hyperbolic step}, if $s_f(z_0)=0$ for some (and hence any) $z_0\in\D$. Otherwise, $f$ is said to be of \emph{positive hyperbolic step}.

\subsection{Universal Covering Maps}

A domain $\Omega\subset\C$ is called \emph{hyperbolic} if $\C\setminus\Omega$ contains at least two points. Throughout this article, we use $\hat{\partial}\Omega$ to denote the boundary of a hyperbolic domain $\Omega$ with respect to the extended complex plane $\widehat{\C}$, and $\partial\Omega$ for the boundary in $\C$.

The uniformization theorem tells us that for any hyperbolic domain $\Omega$, there exists a local biholomorphism $p\colon\D\to\Omega$ with the path-lifting property, called \emph{a universal covering map of $\Omega$}. Moreover, $p$ is unique up to precompostition with automorphisms of $\D$. If $\Omega$ is simply connected, then the universal covering maps are the Riemann maps of $\Omega$. 

The following is an important property about the restriction of universal covering maps, that can be found in \cite[Lemma 2.12]{FJ} or \cite[Property (*)]{zoo}.

\begin{prop}\label{prop:preimage under universal coverings}
Let $\Omega$ be a hyperbolic domain and $p\colon \D\to \Omega$ be a universal covering map. If $D\subset\Omega$ is a simply connected domain, then any preimage $U\subset\D$ of $D$ under $p$ is also simply connected and $p\lvert _U$ is univalent.
\end{prop}

The group of deck transformations of a universal covering map $p$ of a hyperbolic domain $\Omega$ is the group $G$ of automorphisms of $\D$ with the property $p\circ g =p$, for any $g\in G$. It is known that $G$ is isomorphic to the fundamental group of the domain $\Omega$ (see, for example, \cite[Proposition 1.6.9]{Abate}). Moreover, no non-identity element of $G$ has a fixed point in $\D$. So, the non-identity elements of $G$ are either parabolic of hyperbolic automorphisms of $\D$.

If $\eta\colon I\to\Omega$ is a curve, where $I$ is a real interval, then by the term \emph{lift of $\eta$ under $p$}, we mean a curve $\widetilde{\eta}\colon I\to\D$ satisfying $p\circ \widetilde{\eta}=\eta$. All other lifts of the curve $\eta$ are of the form $g\circ \widetilde{\eta}$, for some deck transformation $g\in G$. When $I=[0,1]$ (or $I=[0,+\infty)$), for each $z_0\in p^{-1}(\{\eta(0)\})$ there exists a unique lift $\widetilde{\eta}$ of $\eta$ with $\widetilde{\eta}(0)=z_0$, which we call \emph{the lift of $\eta$ starting from $z_0$}. For $z_1\in p^{-1}(\{\eta(1)\})$, \emph{the lift of $\eta$ ending at $z_1$} is defined analogously.

The isomorphism between the group of deck transformations and the fundamental group gives rise to a ``homotopy lifting property" for universal covering maps, stated below (see \cite[Theorem 12.8]{Zakeri}). 

\begin{lm}\label{lm:homotopic curves}
	Let $\Omega$ be a hyperbolic domain and $p\vcentcolon\D\to\Omega$ be a universal covering map. Suppose that $\eta_1,\eta_2\vcentcolon[0,1]\to\Omega$ are two curves with $\eta_1(0)=\eta_2(0)=\vcentcolon z$ and $\eta_1(1)=\eta_2(1)$. Fix $\widetilde{z}\in p^{-1}(\{z\})$. Denote by $\widetilde{\eta}_1,\widetilde{\eta}_2$ the unique lifts of $\eta_1,\eta_2$, respectively, starting from $\widetilde{z}$. Then, $\eta_1,\eta_2$ are homotopic in $\Omega$ if and only if $\widetilde{\eta}_1(1)=\widetilde{\eta}_2(1)$.
\end{lm}

The limit set $\Lambda(G)$ of the group of deck transformations is defined as $\Lambda(G)=\overline{G(0)}\cap\partial\D$, where $G(0)=\{g(0)\colon g\in G\}$. This definition is independent of the base-point $0$. The limit set is empty if and only if $\Omega$ is simply connected, since in this case $G=\{\mathrm{Id}\}$. The set consisting of all $\zeta\in\Lambda(G)$ for which there exists a sequence $\{g_n\}\subset G$ so that $\{g_n(0)\}$ converges non-tangentially to $\zeta$, is called the \emph{conical limit set} and is denoted by $\Lambda_c(G)$. See \cite[Chapter 2]{Nicholls} for more information on the limit sets of Fuchsian groups.

The connection between the conical limit set and the boundary behaviour of the universal covering map has a long history dating back to Nevanlinna and is captured in the theorem stated below (see \cite[Chapter VII.5]{Nevanlinna} and \cite[Chapter 6]{Nicholls}).
\begin{theorem}\label{th:Hopf-Tsuji-Sullivan}
Suppose that $\Omega$ is a hyperbolic domain, $p\colon\D\to\Omega$ is a universal covering map and $G$ is the group of deck transformations of $p$. The following are equivalent:
\begin{enumerate}
\item $\Lambda_c(G)$ has zero Lebesgue measure in $\partial\D$;
\item $\partial\Omega$ has positive logarithmic capacity;
\item $p$ has radial limits at Lebesgue-almost every $\zeta\in\partial\D$.
\end{enumerate} 
\end{theorem}

Whenever $\partial\Omega$ has positive logarithmic capacity, we are going to write $p^*(\zeta)\vcentcolon=\angle\lim_{r\to1^-}p(r\zeta)$ for the radial limits of $p$ at Lebesgue-almost every $\zeta\in\partial\D$.  

Also relevant to our work is the following taken from \cite[Summary 4.16]{FJ}.

\begin{theorem}\label{th:FJ escaping points}
Let $\Omega$ be a hyperbolic domain and $p\colon\D\to\Omega$ be a universal covering map. If $G$ is the group of deck transformations of $p$, then for a point $e^{i\theta}$ in the unit circle, the following are equivalent:
\begin{enumerate}
\item The set of accumulation points of $\{p(re^{i\theta})\colon r\in[0,1)\}$ is contained in $\hat{\partial}\Omega$;
\item $e^{i\theta}\in\partial\D\setminus\Lambda_c(G)$.
\end{enumerate}
Moreover, a point $e^{i\theta}$ satisfying either of the above conditions is a fixed point of a parabolic deck transformation if and only if $p(re^{i\theta})\to\zeta$ as $r\to1^-$, where $\zeta$ is an isolated point of $\hat{\partial}\Omega$.
\end{theorem}

Theorem \ref{th:FJ escaping points} has the following simple corollary, that will come in handy in later sections. For the proof, it suffices to note that all fixed points of hyperbolic deck transformations lie in $\Lambda_c(G)$ (see \cite[Corollary 2.4.2]{Nicholls}).

\begin{cor}\label{cor:escaping point is not a fixed point}
Let $\Omega$ be a hyperbolic domain and $p\colon\D\to\Omega$ a universal covering map. Let $e^{i\theta}\in\partial\D$ be such that $p(re^{i\theta})\to\zeta$ as $r\to1^-$, where $\zeta$ is a non-isolated point of $\hat{\partial}\Omega$. Then $e^{i\theta}$ is not a fixed point of any non-identity deck transformation of $p$.
\end{cor}

In order to completely decipher the behaviour of a universal covering map close to points of the unit circle, Ferreira and Jove in \cite[Definition 5.6]{FJ} introduced the following definition.  

\begin{definition}\label{def:equivalent curves}
Let $\eta_1,\eta_2\vcentcolon[0,+\infty)\to\Omega$ be two curves landing at the same point $\zeta\in\hat{\partial}\Omega$. We say that $\eta_1,\eta_2$ are \textit{$\Omega$-equivalent} if there exists a continuous function $H\vcentcolon[0,1]\times[0,+\infty)\to \Omega$ such that
\begin{enumerate}
	\item $H(0,t)=\eta_1(t)$ and $H(1,t)=\eta_2(t)$, for all $t\ge0$,
	\item $\lim_{t\to+\infty}H(s,t)=\zeta$, for all $s\in[0,1]$, in the spherical metric.
\end{enumerate}
\end{definition}
Note that the difference between a homotopy and an equivalence of curves landing at $\zeta$ is that we allow the deformation of the starting point of the curves in the latter. We should mention that in \cite{FJ} the curves $\eta_1$ and $\eta_2$ were also required to have the same starting point. But, as was noted in \cite[p. 47]{FJ}, this choice is made for the sake of convenience and does not affect the results to follow.

The condition of $\Omega$-equivalence is indeed an equivalence relation on the set of curves in $\Omega$ landing at a point $\zeta\in\hat{\partial}\Omega$. 

The next lemma is a characterization of equivalent curves that follows from the definition. A version of this characterization is also stated in \cite[Lemma 5.7]{FJ}.   

\begin{lm}\label{lm:equivalence lemma}
Let $\Omega$ be a hyperbolic domain. Two curves $\eta_1,\eta_2\colon[0,+\infty)\to\Omega$ landing at some $\zeta\in\hat{\partial}\Omega$ are $\Omega$-equivalent if and only if there exists a curve $\beta\colon[0,1]\to\Omega$ with $\beta(0)=\eta_1(0)$ and $\beta(1)=\eta_2(0)$, so that $\beta\dotplus\eta_2$ is homotopic to $\eta_1$ in $\Omega$.
\end{lm}

The notion of equivalent curves was used to provide a correspondence between accessible boundary points of a hyperbolic domain and non-tangential limits of the universal covering map. This result, \cite[Theorem 5.8]{FJ}, is stated below.

\begin{theorem}\label{th:FJ landing}
Let $\Omega$ be a hyperbolic domain and $p\vcentcolon\D\to\Omega$ be a universal covering map. If $\eta\vcentcolon[0,+\infty)\to\Omega$ is a curve landing at $\zeta\in\hat{\partial}\Omega$, then there exists a point $e^{i\theta}\in\partial\D$ with the following properties:
\begin{enumerate}
\item $p$ has non-tangential limit $\zeta$ at $e^{i\theta}$;
\item Any lift $\widetilde{\eta}\colon[0,+\infty)\to\D$ of $\eta$ under $p$ lands at $g(e^{i\theta})$, for some deck transformation $g$ of $p$;
\item If $\delta\colon[0,+\infty)\to\Omega$ is another curve landing at $\zeta$, then $\delta$ and $\eta$ are $\Omega$-equivalent if and only if any lift $\widetilde{\delta}$ of $\delta$ under $p$ lands at $g(e^{i\theta})$ for some deck transformation $g$ of $p$.   
\end{enumerate}
\end{theorem}

\begin{figure}[ht]
\centering
\begin{tikzpicture}
\begin{scope}[xshift=-4.5cm]
\draw [fill=black] (0,0) circle (1pt);
\draw [fill=black] (-1,0) circle (1pt);
\draw [fill=black] (-2,0) circle (1pt);
\draw [fill=black] (-3,0) circle (1pt);
\draw [fill=black] (1,0) circle (1pt);

\draw[rounded corners=.2pt, thick, red, join=round, xshift=-1.8cm] plot [smooth] coordinates {(-1,1) (-0.5,1.2) (0,1) (0.5,.8) (1,1) (1.5,1.2) (2,1) (2.5,0.8) (2.75,0.9)};
\draw [red, fill=red, xshift=-1.8cm] (-1,1) circle (1pt);
\node[left, above, red, xshift=-1.8cm] at (-1,1) {$\eta_2$};

\draw[rounded corners=.2pt, thick, blue, join=round] plot [smooth] coordinates {(1,-1) (0.5,-1.2) (0,-1) (-0.5,-.8) (-1,-1) (-1.5,-1.2) (-2,-1) (-2.5,-0.8) (-2.75,-0.9)};
\draw [blue, fill=blue] (1,-1) circle (1pt);
\node[left, above, blue] at (1,-1) {$\eta_1$};
\end{scope}

\begin{scope}[xshift=4.5cm]
\draw [fill=black] (-1,1) circle (1pt);
\draw [fill=black] (-2,1) circle (1pt);
\draw [fill=black] (-3,1) circle (1pt);

\draw[rounded corners=.2pt, thick, blue, join=round] plot [smooth] coordinates { (-0.5,-0.2) (-1,0) (-1.5,0.2) (-2,0) (-2.5,-0.2) (-3,-0) (-3.25,0.1)};
\draw [blue, fill=blue] (-0.5,-0.2) circle (1pt);
\node[left, above, blue] at (-0.5,-0.2) {$\eta_1$};

\draw [fill=black] (-0.7,-1) circle (1pt);
\draw [fill=black] (-1.7,-1) circle (1pt);
\draw [fill=black] (-2.7,-1) circle (1pt);

\draw[rounded corners=.2pt, thick, red, join=round, xshift=-1.5cm, yshift=.5cm] plot [smooth] coordinates { (-0.5,1.2) (0,1) (0.5,.8) (1,1) (1.5,1.2) (2,1) };
\draw [red, fill=red, xshift=-1.5cm, yshift=.5cm] (-0.5,1.2) circle (1pt);
\node[left, above, red, xshift=-1.5cm, yshift=.5cm] at (-0.5,1.2) {$\eta_2$};
\end{scope}

\end{tikzpicture}
\pdftooltip{}{On the left, we have two curves landing at infinity, that are separated by a horizontal sequence, which  is the setting of Lemma \ref{lm:winding number argument}. On the right we have the setting of Lemma \ref{lm:gamma and gamma- not equivalent} where one curve is contained between two sequences extending to the ``left" infinity.}
\caption{The setting of Lemma \ref{lm:winding number argument} (left) and Lemma \ref{lm:gamma and gamma- not equivalent} (right).}
\label{fig:not equiv curves}
\end{figure}
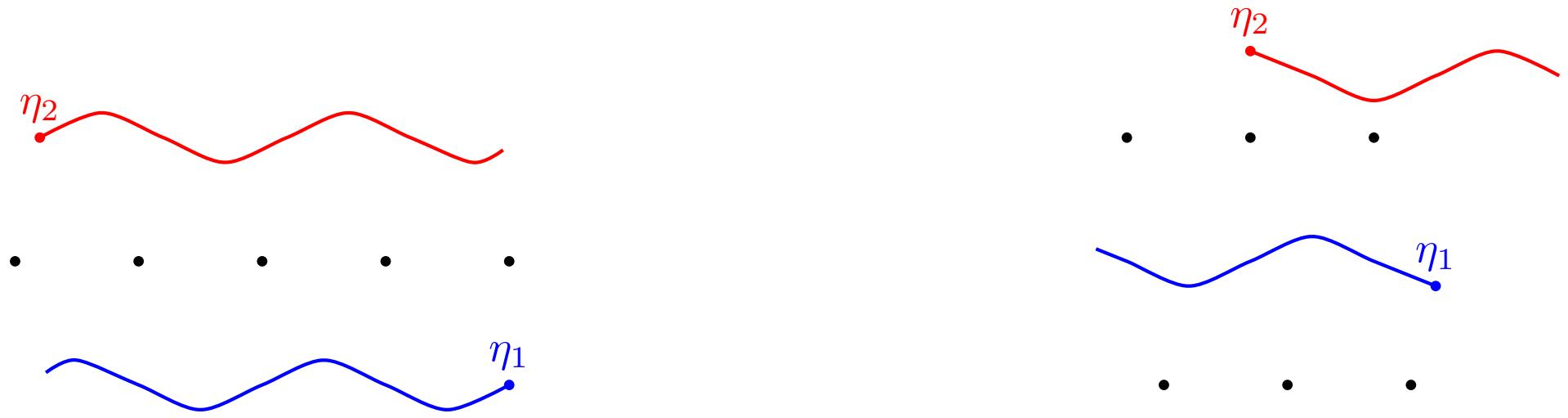

As an example of curves that are not equivalent, we present a lemma that will be useful in later sections (see Figure \ref{fig:not equiv curves} on the left). 

\begin{lm}\label{lm:winding number argument}
Let $\Omega=\C\setminus\{z_0+k\colon k\in\Z\}$, for some $z_0\in\C$. Suppose that $\eta_1,\eta_2\colon [0,+\infty) \to \Omega$ are two curves landing at $\infty$ with $\Im \eta_1(t)<\Im z_0 < \Im \eta_2(t)$, for all $t\geq0$. Then $\eta_1$ and $\eta_2$ are not $\Omega$-equivalent.
\end{lm}

\begin{proof}
Without loss of generality, we assume that $z_0=0$ and so $\Omega=\C\setminus\Z$. Note that $\eta_1$ is $\Omega$-equivalent to the half-line $\delta_1(t)=t-i$, $t\geq0$ and $\eta_2$ is $\Omega$-equivalent to $\delta_2(t)=t+i$, $t\geq0$. Therefore, it suffices to prove that $\delta_1$ and $\delta_2$ are not $\Omega$-equivalent. Let $\beta\colon[0,1]\to\Omega$ be any curve with $\beta(0)=-i$ and $\beta(1)=i$. We are going to prove that $\beta\dotplus\delta_2$ is not homotopic to $\delta_1$ in $\Omega$, so that Lemma \ref{lm:equivalence lemma} yields the desired conclusion. Consider the map $g(z)=\frac{1}{z}$, which maps $\Omega$ conformally onto the domain $\widehat{\Omega}\vcentcolon= \C\setminus\left(\left\{\tfrac{1}{k}\colon k\in\Z^*\right\}\cup \{0\}\right)$. Write $\widehat{\delta}_1=g\circ\delta_1$, $\widehat{\delta}_2=g\circ\delta_2$ and $\widehat{\beta}=g\circ\beta$. Since $g$ is a conformal homeomorphism, it suffices to show that $\widehat{\beta}\dotplus\widehat{\delta}_2$ is not homotopic to $\widehat{\delta}_1$ in $\widehat{\Omega}$. Observe that we can find some $r_0>0$ small enough so that $\overline{D(0,r_0)}\cap[\widehat{\beta}]=\emptyset$. Choose $k_0\in\N$ such that $\tfrac{1}{k_0}<r_0$. Then, in the domain $\C\setminus\left\{-\tfrac{1}{k_0},\tfrac{1}{k_0}\right\}$ the curve $\widehat{\beta}$ is homotopic to a simple curve whose trace does not intersect $[\widehat{\delta}_1]$ or $[\widehat{\delta}_2]$, except at the endpoints. Reparametrize $\widehat{\delta}_1$ and $\widehat{\delta}_2$ so that $\widehat{\delta}_1,\widehat{\delta}_2\colon [0,1]\to \C\setminus\left\{-\tfrac{1}{k_0},\tfrac{1}{k_0}\right\}$ with $\widehat{\delta}_1(1)=\widehat{\delta}_2(1)=0$. Define the curve $\widehat{\delta}_1^-(t)=\widehat{\delta}_1(1-t)$, which is the reverse curve of $\widehat{\delta}_1$. Then, the curve $\widehat{\beta}\dotplus \widehat{\delta}_2\dotplus\widehat{\delta}^-_1$ is homotopic in $\C\setminus\left\{-\tfrac{1}{k_0},\tfrac{1}{k_0}\right\}$ to a simple closed curve which contains one of the points $-\tfrac{1}{k_0}, \tfrac{1}{k_0}$ in its interior. This means that $\widehat{\beta}\dotplus\widehat{\delta}_2$ is not homotopic to $\widehat{\delta}_1$ in $\C\setminus\left\{-\tfrac{1}{k_0},\tfrac{1}{k_0}\right\}$ and thus they are not homotopic in $\widehat{\Omega}$.
\end{proof}

The ideas in the proof of Lemma \ref{lm:winding number argument} can be easily adapted to prove the following (see Figure \ref{fig:not equiv curves} on the right). 

\begin{lm}\label{lm:gamma and gamma- not equivalent}
Let $\Omega=\C\setminus\left(\{z_1-n\colon n\in\N\}\cup\{z_2-n\colon n\in\N\}\right)$, for some $z_1,z_2\in\C$ with $\Im z_1<\Im z_2$. Suppose that $\eta_1\colon[0,+\infty)\to\Omega$ is a curve with $\Im \eta_1(t)\in (\Im z_1,\Im z_2)$, for all $t\geq0$, and $\Re \eta_1(t)\to-\infty$. If $\eta_2\colon[0,+\infty)\to\Omega$ is another curve such that $\Re\eta_2(t)\to+\infty$, as $t\to+\infty$, then $\eta_1$ and $\eta_2$ are not $\Omega$-equivalent.
\end{lm}

\subsection{Hyperbolic geometry in planar domains}

The uniformization theorem allows us to transfer the hyperbolic metric from the unit disc to any hyperbolic domain $\Omega$. If $p\colon\D\to\Omega$ is any universal covering map of $\Omega$, then \emph{the hyperbolic metric of $\Omega$} is the unique Riemannian metric $\lambda_\Omega(z)\lvert dz\rvert$ satisfying
\begin{equation}\label{eq:hyperbolic metric in hyp.dom}
\lambda_\Omega(p(z))\lvert p'(z)\rvert \lvert dz\rvert= \lambda_\D(z)\lvert dz \rvert, \quad \text{for all }z\in\D. 
\end{equation}
The quantity $\lambda_\Omega(z)$ is called the \emph{hyperbolic density} of $\Omega$. 

The \emph{hyperbolic length} of a piecewise $C^1$ curve $\eta\colon I\to\Omega$ is defined as 
\begin{equation}\label{eq:hyperbolic length in hyp.dom}
\ell_\Omega(\eta)=\int_\eta \lambda_\Omega(z)\lvert dz\rvert.
\end{equation}
Using \eqref{eq:hyperbolic length in hyp.dom}, we can define the \emph{hyperbolic distance in $\Omega$} as 
\begin{equation}\label{eq:hyperbolic distance in hyp.dom}
d_\Omega(z,w)=\inf_\eta\ell_\Omega(\eta), \quad\text{for }z,w\in\Omega,
\end{equation}
where the infimum is taken over all piecewise $C^1$ curves in $\Omega$ that join $z$ and $w$. For a point $z\in\Omega$ and a non-empty set $A\subset\Omega$, we write
\begin{equation}
d_\Omega(z,A)\vcentcolon=\inf\{d_\Omega(z,a)\colon a\in A\}.
\end{equation}

Applying \eqref{eq:hyperbolic metric in hyp.dom} to \eqref{eq:hyperbolic length in hyp.dom}, we can see that a universal covering map preserves hyperbolic lengths. That is, if $\eta\colon I\to\Omega$ is a piecewise $C^1$ curve and $\widetilde{\eta}$ one of its lifts in $\D$ under the universal covering map $p$, then $\ell_\D(\widetilde{\eta})=\ell_\Omega(\eta)$. 

The same, however, does not hold for hyperbolic distances, where $p$ acts merely as a contraction:
\begin{equation}\label{eq:universal covering is a contration}
d_\Omega(p(z),p(w))\leq d_\D(z,w),\quad \text{for all }z,w\in\D.
\end{equation}
When $\Omega$ is simply connected, and thus $p$ is a Riemann map, \eqref{eq:universal covering is a contration} is indeed an equality for any $z,w\in\D$.

The classical Schwarz--Pick lemma extends to hyperbolic domains and yields that for any holomorphic map $f\colon \Omega_1\to\Omega_2$ between hyperbolic domains $\Omega_1,\Omega_2$, we have 
\begin{equation}\label{eq:scharz-pick for density}
\lambda_{\Omega_2}(f(z)) \lvert f'(z) \rvert \leq \lambda_{\Omega_1}(z),\quad \text{for all }z\in\Omega_1.
\end{equation}
Integrating along paths and taking an infimum in \eqref{eq:scharz-pick for density}, we obtain
\begin{equation}\label{eq:schwarz-pick in hyp.dom}
d_{\Omega_2}(f(z),f(w))\leq d_{\Omega_1}(z,w),\quad\text{for all }z,w\in\Omega_1.
\end{equation}

Applying \eqref{eq:scharz-pick for density} to the identity map implies that whenever $\Omega_1\subset\Omega_2$, we have 
\begin{equation}\label{eq:domain monotinicity for density}
\lambda_{\Omega_2}(z)\leq \lambda_{\Omega_1}(z)\quad \text{for all }z\in\Omega_1,
\end{equation}
and similarly
\begin{equation}\label{eq:domain monotonicity}
d_{\Omega_2}(z,w)\leq d_{\Omega_1}(z,w)\quad \text{for all }z,w\in\Omega_1.
\end{equation}

Inequalities \eqref{eq:domain monotinicity for density} and \eqref{eq:domain monotonicity} are often called the \emph{domain monotonicity property} of the hyperbolic density and distance, respectively, and prove useful when estimating hyperbolic distances.

For example, if $\mathrm{dist}(z,\partial\Omega)$ denotes the Euclidean distance of a point $z\in\Omega$ from the boundary of a hyperbolic domain $\Omega$, then the disc $D_z\vcentcolon=D(z,\mathrm{dist}(z,\partial\Omega))$ is contained in $\Omega$. Applying \eqref{eq:domain monotinicity for density} and \eqref{eq:hyperbolic metric in hyp.dom}, we get that
\begin{equation}\label{eq:quasihyperbolic estimate}
\lambda_\Omega(z)\leq \lambda_{D_z}(z)=\frac{1}{\mathrm{dist}(z,\partial\Omega)}, \quad\text{for all }z\in\Omega.
\end{equation}

Of particular interest to us is also the next estimate on the twice punctured plane $\C_{01}\vcentcolon=\C\setminus\{0,1\}$ which, in some sense, is the ``largest" hyperbolic domain.
\begin{lm}[{\cite[p.687, (9.4.21)]{Hayman}}]\label{lm:Hayman}
	If $w_1,w_2\in\C_{01}$ are such that $0<\lvert w_2\rvert<R\leq 1$ and $\lvert w_1\rvert\geq R$, then
	\begin{equation*}
		d_{\C_{01}}(w_1,w_2)>\frac{1}{2}\log\frac{\lvert\log \lvert w_2\rvert\, \rvert}{\pi+\lvert\log R \rvert}.
	\end{equation*}
\end{lm}

\begin{cor}\label{cor:Hayman cor}
Let $\{z_n\},\{w_n\}\subset\C_{01}$ be two sequences. 
\begin{enumerate}
\item If $\{z_n\}$ converges to zero and $\{ w_n  \}$ is bounded away from zero, then
\[
\lim_{n\to+\infty}d_{\C_{01}}(z_n,w_n)\to+\infty.
\]
\item If $\{z_n\}$ converges to infinity and $\{ w_n  \}$ is bounded, then
\[
\lim_{n\to+\infty}d_{\C_{01}}(z_n,w_n)\to+\infty.
\]
\end{enumerate}
\end{cor}
Part (1) of Corollary \ref{cor:Hayman cor} follows immediately from Lemma \ref{lm:Hayman}, while for part (2) we use part (1) and the fact the the inversion $z\mapsto\tfrac{1}{z}$ is a conformal automorphism of $\C_{01}$ and thus a hyperbolic isometry. 

We also require an estimate for the hyperbolic density of $\C_{01}(z)$, found in \cite[Theorem 9.13]{Hayman}.

\begin{theorem}\label{th:Hayman density estimate}
For any $z\in\C_{01}$, we have
\[
\lambda_{\C_{01}}(z)\geq \frac{1}{2\lvert z\rvert \left(\lvert \log \lvert z\rvert \, \rvert +10\pi\right)}.
\]
\end{theorem}

We end this section by describing the geodesics of the hyperbolic distance in a hyperbolic domain. A curve $\eta\colon I \to\Omega$, for some interval $I\subset\R$, is called \emph{a hyperbolic geodesic of $\Omega$} if there exists a hyperbolic geodesic $\widetilde{\eta}\colon I\to\D$ of the unit disc, such that $p\circ \widetilde{\eta}=\eta$. Although this is not the standard way of defining geodesics of Riemannian metrics, in hyperbolic domains the two are equivalent (see \cite[Proposition 1.7.3.]{Abate}). 

Given any two distinct points $z, w\in\Omega$, there always exists a hyperbolic geodesic of $\Omega$ joining $z$ and $w$. In fact there are infinitely many such geodesics, unless $\Omega$ is simply connected. Furthermore, by the homotopy lifting property in Lemma \ref{lm:homotopic curves} and the uniqueness of hyperbolic geodesics of $\D$, there exists a unique hyperbolic geodesic of $\Omega$ in each homotopy class of curves joining $z$ and $w$.

Although hyperbolic geodesics of a multiply connected hyperbolic domain may not be minimizers of hyperbolic distances, they minimize lengths within their homotopy class.
\begin{lm}\label{lm:geodesics minimizers in homotopy class} 
Let $\eta\colon[0,1]\to\Omega$ by a hyperbolic geodesic of a hyperbolic domain $\Omega$. If $\delta\colon[0,1]\to\Omega$ is a curve that is homotopic to $\eta$ in $\Omega$, then $\ell_\Omega(\eta)\leq \ell_\Omega(\delta)$.
\end{lm}

\begin{proof}
Let $p\colon\D\to\Omega$ be a universal covering map of $\Omega$. Since $\eta$ and $\delta$ are homotopic in $\Omega$, by Lemma \ref{lm:homotopic curves}, there exist lifts $\widetilde{\eta},\widetilde{\delta}$ of $\eta,\delta$ under $p$, respectively, that have the same endpoints. But, $\widetilde{\eta}$ is a hyperbolic geodesic of $\D$. So,
\[
\ell_\Omega(\eta)=\ell_\D(\widetilde{\eta})\leq \ell_\D(\widetilde{\delta})=\ell_\Omega(\delta). \qedhere
\]
\end{proof}

\section{Hyperbolic or parabolic?}\label{sec:parabolicity}

This section is dedicated to proving Theorem \ref{TH:PARABOLICITY}. Let us describe the construction and the properties of the curve $\gamma$ in Theorem \ref{TH:PARABOLICITY} in greater detail. As usual, we fix a Koenigs-type domain $\Omega\subsetneq \C$ with $0\in\Omega$ and let $p\vcentcolon\D\to\Omega$ be its unique universal covering map with $p(0)=0$ and $p'(0)>0$. For a point $z_1\in p^{-1}(\{1\})$, we use $\phi$ to denote the unique function $\phi\vcentcolon\D\to\D$ satisfying $\phi(0)=z_1$ and $p(\phi(z))=p(z)+1$, for all $z\in\D$. We denote the Denjoy--Wolff point of $\phi$ by $\tau\in\partial\D$. Throughout this section, the notation $\Omega,p,z_1,\phi,\tau$ will refer to the aforementioned objects.

Let $\widetilde{\gamma}_1\vcentcolon[0,1]\to\D$ be the Euclidean line segment joining 0 and $z_1$, parametrized as $\widetilde{\gamma}_1(t)=tz_1$. Define the curve $\gamma_1\colon[0,1]\to\Omega$ as $\gamma_1=p\circ \widetilde{\gamma}_1$. For each $n\in\N$, we can consider the curves $\gamma_n\vcentcolon[0,1]\to\Omega$ with
\begin{equation}\label{eq:definition of gamma n}
	\gamma_n(t)=\gamma_1(t)+n-1, \quad t\in[0,1].
\end{equation}
The endpoints of $\gamma_n$ are $n-1$ and $n$. Furthermore, define $\widetilde{\gamma}_n\vcentcolon[0,1]\to\D$ with
\begin{equation}\label{eq:definition of tilde gamma n}
	\widetilde{\gamma}_n(t)=\phi_{n-1}(\widetilde{\gamma}_1(t)), \quad t\in[0,1].
\end{equation}
The endpoints of each $\widetilde{\gamma}_n$ are $\phi_{n-1}(0)$ and $\phi_n(0)$. Observe that
\begin{equation*}
	p\circ\widetilde{\gamma}_n(t)=p\circ\phi_{n-1}\circ\widetilde{\gamma}_1(t)=p\circ\widetilde{\gamma}_1(t)+n-1=\gamma_1(t)+n-1=\gamma_n(t),
\end{equation*} 
for all $t\ge0$. Thus, $\widetilde{\gamma}_n$ is a lift of $\gamma_n$ under $p$. 

Next, we consider the concatenation $\gamma\vcentcolon=\gamma_1\dotplus \gamma_2\dotplus\cdots$ of all $\gamma_n$. The chosen parametrization for $\gamma$ is $\gamma\colon[0,+\infty)\to\Omega$ with
\begin{equation}\label{eq:definition of gamma}
	\gamma(t)=\gamma_{\lfloor t\rfloor+1}(t-\lfloor t\rfloor), \quad t\ge0,
\end{equation}
where $\lfloor\cdot\rfloor$ denotes the floor function. Likewise, let $\widetilde{\gamma}\vcentcolon[0,+\infty)\to\D$ with
\begin{equation}\label{eq:definition of tilde gamma}
	\widetilde{\gamma}(t)=\widetilde{\gamma}_{\lfloor t\rfloor+1}(t-\lfloor t\rfloor), \quad t\ge0,
\end{equation}
be the concatenation of all $\widetilde{\gamma}_n$. Note that $\gamma(n)=n$ and $\widetilde{\gamma}_n(n)=\phi_n(0)$, for all $n\in\N\cup\{0\}$, due to \eqref{eq:definition of gamma n} and \eqref{eq:definition of tilde gamma n}. Since each $\widetilde{\gamma}_n$ is a lift of $\gamma_n$ under $p$, it is easy to see that $\widetilde{\gamma}$ is a lift of $\gamma$ under $p$ and, in fact, it is the unique lift of $\gamma$ starting from 0. 

By construction, the curve $\gamma$ lands at $\infty\in\hat{\partial}\Omega$. So, by Theorem \ref{th:FJ landing}, the lift $\widetilde{\gamma}$ lands at some point of $\partial\D$. However, the sequence of iterates $\{\phi_n(0)\}$ is contained in the trace of $\widetilde{\gamma}$, and converges to the Denjoy--Wolff point $\tau$ of $\phi$. Therefore, $\widetilde{\gamma}$ lands at $\tau$.

From now on, we include the curves $\gamma$, $\widetilde{\gamma}$, $\gamma_n$ and $\widetilde{\gamma}_n$ in our fixed notation for this section.

\begin{rem}\label{rem:uniqueness of gamma}
The construction of the curve $\gamma$ depends on the initial choice of the line segment $\widetilde{\gamma}_1$ joining $0$ and $\phi(0)=z_1$. But, any other curve in $\D$ joining $0$ and $z_1$, say $\widetilde{\delta}_1$, is homotopic in $\D$ to $\widetilde{\gamma}_1$. If we follow the procedure of defining $\delta_1=p\circ \widetilde{\delta}_1$ and $\delta_n=\delta_1+n-1$ we described above, we end up with a curve $\delta=\delta_1\dotplus\delta_2\dotplus\cdots$ in $\Omega$ starting from 0 and landing at $\infty$. Simple arguments then show that since $\widetilde{\gamma}_1$ and $\widetilde{\delta}_1$ were homotopic in $\D$, the curves $\delta$ and $\gamma$ are homotopic in $\Omega$. Therefore, once the preimage $z_1\in p^{-1}(\{1\})$ has been chosen, the curve $\gamma$ is unique up to homotopy of curves in $\Omega$ fixing $0$ and $\infty$. 
\end{rem}

\begin{rem}\label{rem:curves with different starting points}
We can follow a process similar to the construction of $\gamma$ and $\widetilde{\gamma}$ in order to obtain curves that contain the orbit of any point of $\D$ under $\phi$. To see this, fix $z_0\in\D$ and let $\widetilde{\eta}_1\colon[0,1]\to\D$ be the Euclidean line segment in $\D$ joining $z_0$ and $\phi(z_0)$. The curve $\widetilde{\eta}_n\vcentcolon=\phi_{n-1}\circ \widetilde{\eta}_1$ joins $\phi_{n-1}(z_0)$ and $\phi_n(z_0)$, for all $n\in\N$. We parametrize the concatenation $\widetilde{\eta}\vcentcolon=\widetilde{\eta}_1\dotplus\widetilde{\eta}_2\dotplus\cdots$, as $\widetilde{\eta}\colon[0,+\infty)\to\D$ with $\widetilde{\eta}(n)=\phi_n(z_0)$ for all $n\in\N\cup\{0\}$. Next, define $\eta_n\vcentcolon=p\circ\widetilde{\eta}_n$ and $\eta\vcentcolon=p\circ\widetilde{\eta}$. Observe that $\eta=\eta_1\dotplus \eta_2\dotplus\cdots$ and $\eta(n)=p(z_0)+n$, for all $n\in\N\cup\{0\}$. Then $\widetilde{\eta}$ is the unique lift of $\eta$ starting from $z_0$. Since, $\eta$ lands at $\infty$, Theorem \ref{th:FJ landing} tells us that $\widetilde{\eta}$ lands at some $\zeta\in\partial\D$. But, because $\{\phi_n(z_0)\}\subset [\widetilde{\eta}]$, the Denjoy--Wolff theorem implies that $\widetilde{\eta}$ lands at $\tau$. Now, as $\eta$ has a lift landing at the same point as a lift of $\gamma$, Theorem \ref{th:FJ landing} yields that $\eta$ and $\gamma$ are $\Omega$-equivalent.
\end{rem}

We now present some preparatory material for the proof of Theorem \ref{TH:PARABOLICITY}. The first is a comparison principle for lifts in nested domains. 

\begin{lm}\label{lm:comparison principle}
Suppose that $\Omega_1,\Omega_2$ are Koenigs-type domains with $0\in\Omega_1\subset\Omega_2\subsetneq\C$. Let $\gamma\vcentcolon=\gamma_1\dotplus\gamma_2\dotplus\cdots$ be a curve in $\Omega_1$ as described above and denote by $\phi^1\colon\D\to\D$ the non-elliptic map associated with the configuration $(\Omega_1,\gamma)$. By $\phi^2\colon\D\to\D$ we denote the non-elliptic map associated with the configuration $(\Omega_2,\gamma)$.
\begin{enumerate}
\item If $\phi^1$ is parabolic, then so is $\phi^2$.
\item If $\phi^2$ is hyperbolic, then so is $\phi^1$.
\end{enumerate}
\end{lm}

\begin{proof}
For $n\in\N$, let $\delta^1_n\colon[0,n]\to\Omega_1$ be the hyperbolic geodesic of $\Omega_1$ with $\delta^1_n(0)=0$ and $\delta^1_n(n)=n$ that lies in the homotopy class of the curve $\gamma_1\dotplus\gamma_2\dotplus\cdots \dotplus\gamma_n$ in $\Omega_1$. Consider the universal covering map $p^1\colon\D\to\Omega_1$ with $p^1(0)=0$ and ${p^1}'(0)>0$. Let $\widetilde{\delta}^1_n$ be the unique lift of $\delta^1_n$ under $p^1$, starting from 0. Then, $\widetilde{\delta}^1_n$ is homotopic to the curve $\widetilde{\gamma}_1\dotplus\widetilde{\gamma}_2\dotplus\cdots\dotplus\widetilde{\gamma}_n$, which is the unique lift of $\gamma_1\dotplus\gamma_2\dotplus\cdots \dotplus\gamma_n$ starting from $0$. By construction, $\widetilde{\gamma}_1\dotplus\widetilde{\gamma}_2\dotplus\cdots\dotplus\widetilde{\gamma}_n(n)=\phi^1_n(0)$, where $\phi^1_n(0)$ denotes the $n$-th iterate of the point $0$ under $\phi^1$. Since homotopic curves have the same endpoints, we get that $\widetilde{\delta}^1_n(n)=\phi^1_n(0)$; i.e. $\widetilde{\delta}^1_n$ is the unique hyperbolic geodesic of $\D$ joining 0 and $\phi^1_n(0)$. This implies that 
\begin{equation}\label{eq:comparison eq1}
d_\D(0,\phi^1_n(0))=\ell_\D(\widetilde{\delta}^1_n)=\ell_{\Omega_1}(\delta^1_n)\geq \ell_{\Omega_2}(\delta^1_n),\quad \text{for all } n\in\N.
\end{equation}
Now, let $\delta^2_n\colon[0,n]\to\Omega_2$ be the unique hyperbolic geodesic of $\Omega_2$ with $\delta^2_n(0)=0$ and $\delta^2_n(n)=n$ that lies in the homotopy class of $\gamma_1\dotplus\gamma_2\dotplus\cdots \gamma_n$ in $\Omega_2$. Arguing similarly, we have that
\begin{equation}\label{eq:comparison eq2}
d_\D(0,\phi^2_n(0))=\ell_{\Omega_2}(\delta^2_n),\quad \text{for all } n\in\N.
\end{equation}
Note that since $\Omega_1\subset\Omega_2$, the curves $\delta^1_n$ and $\gamma_1\dotplus\gamma_2\dotplus\cdots \dotplus\gamma_n$ are also homotopic in $\Omega_2$. Hence, $\delta^1_n$ and $\delta^2_n$ are homotopic in $\Omega_2$. Because $\delta^2_n$ is a hyperbolic geodesic of $\Omega_2$, Lemma \ref{lm:geodesics minimizers in homotopy class} tells us that
\begin{equation}\label{eq:comparison eq3}
\ell_{\Omega_2}(\delta^1_n)\geq \ell_{\Omega_2}(\delta^2_n),\quad \text{for all } n\in\N.
\end{equation}
Combining \eqref{eq:comparison eq1}, \eqref{eq:comparison eq2} and \eqref{eq:comparison eq3} yields
\[ 
d_\D(0,\phi^1_n(0))\geq d_\D(0,\phi^2_n(0)),\quad  \text{for all } n\in\N,
\]
and so 
\begin{equation}\label{eq:comparison eq4}
\lim_{n\to+\infty} \frac{d_\D(0,\phi^1_n(0))}{n}\geq \lim_{n\to+\infty} \frac{d_\D(0,\phi^2_n(0))}{n}.
\end{equation}
The result follows immediately from \eqref{eq:comparison eq4} and the characterization of hyperbolic and parabolic self-maps in Proposition \ref{prop:divergence rate characterization}.  
\end{proof}

Next, we characterise the type of the lift $\phi$ in a domain that is completely translation-invariant.

\begin{lm}\label{lm:translation invariant domain}
Suppose that $\Omega\subsetneq\C$ is a domain satisfying $\Omega+1=\Omega$. Let $\phi\colon\D\to\D$ be the non-elliptic map associated with the configuration $(\Omega,\gamma)$, as usual. Define $\gamma_{-k}=\gamma_1-k$, for $k\in\N$, and $\gamma_-=\gamma_{-1}\dotplus\gamma_{-2}\dotplus\cdots$. If $\gamma_-$ and $\gamma$ are not $\Omega$-equivalent, then $\phi$ is hyperbolic. 
\end{lm}

\begin{proof}
Since $z\mapsto z+1$ is a conformal automorphism of $\Omega$, \cite[Proposition 1.6.14 (iv)]{Abate} implies that the lift $\phi$ is an automorphism of $\D$. Recall that by the construction of $\phi$, the unique lift $\widetilde{\gamma}_1\colon[0,1]\to\D$ of $\gamma_1$ starting from 0 satisfies $\widetilde{\gamma}_1(1)=z_1=\phi(0)$. Observe that $\gamma_{-1}=\gamma_1-1$ is a curve in $\Omega$ that starts from $-1$ and ends at 0. Let $\widetilde{\gamma}_{-1}$ be its unique lift in $\D$ that ends at 0. Write $w_1=\widetilde{\gamma}_{-1}(0)\in p^{-1}(\{-1\})$. Note that $p\circ \phi\circ\widetilde{\gamma}_{-1}=p\circ \widetilde{\gamma}_{-1}+1=\gamma_{-1}+1=\gamma_1$, meaning that $\phi\circ\widetilde{\gamma}_{-1}$ is a lift of $\gamma_1$ with $\phi(\widetilde{\gamma}_{-1}(1))=\phi(0)=z_1$. So, $\phi\circ \widetilde{\gamma}_{-1}=\widetilde{\gamma}_1$ and thus $\phi(w_1)=0$.\\
By assumption, the map $z\mapsto z-1$ is also a conformal automorphism of $\Omega$. So, there exists a unique conformal automorphism $\psi\colon\D\to\D$ which is a lift of $z\mapsto z-1$ under $p$ and satisfies $\psi(0)=w_1$. Observe that $\phi\circ\psi$ is a conformal automorphism of $\D$ satisfying $p\circ\phi\circ\psi=p$. Thus $\phi\circ\psi$ is a deck transformation of $p$. But $\phi\circ\psi(0)=\phi(w_1)=0$ and so $\phi\circ\psi=\mathrm{Id}$, or equivalently $\psi=\phi^{-1}$.\\
Let $\widetilde{\gamma}_{-}$ be the unique lift of $\gamma_{-}$ starting at 0. By construction of the lift $\widetilde{\gamma}$ of $\gamma$, we have that $\widetilde{\gamma}(n)=\phi_n(0)$ (see \eqref{eq:definition of tilde gamma n} and \eqref{eq:definition of tilde gamma}). Similar arguments show that $\widetilde{\gamma}_-(n)=\psi_n(0)=\phi^{-1}_n(0)$. Because $\gamma_-$ and $\gamma$ are not $\Omega$-equivalent, and both curves land at the point at infinity, Theorem \ref{th:FJ landing} tells us that the lift $\widetilde{\gamma}$ lands at some $e^{i\theta_1}$, while $\widetilde{\gamma}_-$ lands at $e^{i\theta_2}$ with $\theta_1\neq\theta_2$. So, $\phi_n(0)\to e^{i\theta_1}$ and $\phi^{-1}_n(0)\to e^{i\theta_2}$, as $n\to+\infty$. So the automorphism $\phi$ has an attracting and a repelling boundary fixed point, which means that it is hyperbolic. 
\end{proof}

Our final preliminary step is a standard result from the theory of semigroups of holomorphic functions, found in \cite[Corollary 2.2]{CDM}.

\begin{lm}\label{lm:linearization on whc}
Suppose that $A\subsetneq\C$ is a wide horizontal corridor and $g\colon\D\to A$ is a Riemann map. The non-elliptic map $\phi(z)=g^{-1}(g(z)+1)$ is parabolic.
\end{lm}

We are now ready to prove Theorem \ref{TH:PARABOLICITY}. The proof will be split into two parts. We start with the sufficient condition for the lift $\phi$ to be parabolic. 

\begin{prop}
If $\Omega$ contains a wide horizontal corridor $A$ such that $\gamma$ is $\Omega$-equivalent to a half-line $\{a+t\colon t\geq0\}$, for some $a\in A$, then $\phi$ is parabolic.  
\end{prop}

\begin{proof}
Consider the parametrization $\alpha\vcentcolon[0,+\infty)\to \Omega$, of $\{a+t\colon t\ge0\}$, with $\alpha(t)=a+t$. Recall that $\widetilde{\gamma}$, the lift of $\gamma$ starting at 0, lands at the Denjoy--Wolff point $\tau$ of $\phi$. Since $\alpha$ and $\gamma$ are $\Omega$-equivalent, Theorem \ref{th:FJ landing} implies that there exists a lift $\widetilde{\alpha}$ of $\alpha$ under $p$ that also lands at $\tau$. Also, $p$ has non-tangential limit $\infty$ at $\tau$. We claim that $\widetilde{\alpha}$ is the only lift of $\alpha$ landing at $\tau$. Denoting by $G$ the group of deck transformations of $p$, Theorem \ref{th:FJ landing} implies that every lift of $\alpha$ lands at some point $g(\tau)$, where $g\in G$. But since $\widetilde{\alpha}$ already lands at $\tau$, if any other lift landed at $\tau$, we would get $g(\tau)=\tau$, for some $g\in G\setminus\{\textup{Id}\}$. Since $\infty$ is not an isolated point of $\hat{\partial}\Omega$, Corollary \ref{cor:escaping point is not a fixed point} yields a contradiction and our claim is proved.
	Let $z_0=\widetilde{\alpha}(0)\in p^{-1}(\{a\})$ be the starting point of $\widetilde{\alpha}$. Note that, by construction, for any $n\in\N$ we have
	\[
	p\circ \phi_n\circ \widetilde{\alpha} (t) = p\circ \widetilde{\alpha}(t)+n=\alpha(t)+n=\alpha(t+n).	
	\]
	This means that the curve $[\phi_n\circ \widetilde{\alpha}]$ is contained in the trace of a lift of $\alpha$. So, $\phi_n\circ\widetilde{\alpha}$ lands at some $g(\tau)$, due to Theorem \ref{th:FJ landing}. Since $\widetilde{\alpha}$ lands at $\tau$, Lindel\"of's theorem \cite[Theorem 2.4.2]{Abate} tells us that $\phi_n$ has non-tangential limit equal to $g(\tau)$, as $z\to\tau$. Since $\tau$ is the Denjoy--Wolff point of $\phi$, the curve $\phi_n\circ\widetilde{\alpha}$ lands at $\tau$. The uniqueness of the lift $\widetilde{\alpha}$ implies that $[\phi_n\circ\widetilde{\alpha}]$ is contained in $[\widetilde{\alpha}]$, for any $n\in\N$. Hence, $\phi_n(z_0)=\phi_n\circ\widetilde{\alpha}(0)\in\widetilde{\alpha}([0,+\infty))$, for all $n\in\N$.\\	
	Since the wide horizontal corridor $A$ is simply connected, the connected components of $p^{-1}(A)$ are also simply connected and the restriction of $p$ to any such component is univalent, by Theorem \ref{prop:preimage under universal coverings}. So, there exists a unique connected component $U\subseteq\D$ of $p^{-1}(A)$ that contains $[\widetilde{\alpha}]$. So, $\{\phi_n(z_0)\}\subset U$, and
	\begin{equation}\label{eq:reverse 1}
		d_{\D}(z_0,\phi_n(z_0))\le d_U(z_0,\phi_n(z_0))=d_A(a,a+n),
	\end{equation}
	where the inequality follows from the fact that $U\subset \D$, and the equality from the univalence of $p$ on $U$.\\	
	Let $h\colon \D\to A$ be a Riemann map of the wide horizontal corridor $A$. The function $\psi(z)\vcentcolon=h^{-1}(h(z)+1)$ is a non-elliptic holomorphic self-map of $\D$, which is parabolic due to Lemma \ref{lm:linearization on whc}. Thus, Proposition \ref{prop:divergence rate characterization} and the conformal invariance of the hyperbolic distance yield 	
	\begin{equation}\label{eq:reverse 2}
	\lim_{n\to+\infty}\frac{d_{A}(a,a+n)}{n} = \lim_{n\to+\infty}\frac{d_{\D}(h^{-1}(a),\psi_n(h^{-1}(a)))}{n}=0.
	\end{equation}
	Combining \eqref{eq:reverse 1}, \eqref{eq:reverse 2} we obtain
	\begin{equation*}
		\lim_{n\to+\infty}\frac{d_{\D}(z_0,\phi_n(z_0))}{n}=0,
	\end{equation*}
	which, again by Proposition \ref{prop:divergence rate characterization}, shows that $\phi$ is parabolic.
\end{proof}

Next, we prove the necessary conditions for $\phi$ to be parabolic stated in Theorem \ref{TH:PARABOLICITY}. 

\begin{prop}
If $\phi$ is parabolic, then $\Omega$ contains a wide horizontal corridor $A$ and $\gamma$ is $\Omega$-equivalent to $\{a+t\colon t\geq0\}$, for some $a\in A$.
\end{prop}

\begin{proof}
	We first show that $\Omega$ contains a wide horizontal corridor. If not, we can find sequences $\{R_j\},\{R_j'\}\subset\R$ and $\{\xi_j\},\{\xi_j'\}\subset[0,1)$ such that $R_j$ increases to $+\infty$, $R_j'$ decreases to $-\infty$, as $j\to+\infty$, and the points $\xi_j+k+iR_j,\ \xi_j'+k+iR_j'$ lie in $\C\setminus\Omega$ for all $k\in\Z$ and all $j\in\N$. Passing to subsequences, if necessary, we can assume that 
	\begin{equation}\label{eq:parabolicity eq1}
	[\gamma]\subset \{z\in\C\colon R_1'<\Im z <R_1\}.
	\end{equation}
	Consider the domain 
	\begin{equation}\label{eq:parabolicity eq2}
	\Omega_0=\C\setminus\bigcup_{j=1}^{+\infty}\left(\{\xi_j+k+iR_j\colon k \in\Z\}\cup \{\xi_j'+k+iR_j'\colon k\in\Z\}\right),
	\end{equation}
	which satisfies $\Omega_0+1=\Omega_0$ and $\Omega\subset\Omega_0$. Recall that $\gamma=\gamma_1\dotplus\gamma_2\dotplus\cdots$. In $\Omega_0$ we can define the curves $\gamma_{-k}\vcentcolon=\gamma_1-k$, for $k\in\N$ and $\gamma_-=\gamma_{-1}\dotplus\gamma_{-2}\dotplus\cdots$. From \eqref{eq:parabolicity eq1} we have that 
	\[
	[\gamma_-]\subset \{z\in\C\colon R_1'<\Im z <R_1\}.
	\]
	Then Lemma \ref{lm:gamma and gamma- not equivalent} is applicable to $\gamma$ and $\gamma_-$, and yields that these two curves are not $\Omega_0$-equivalent. So, according to Lemma \ref{lm:translation invariant domain}, the non-elliptic map $\phi_0\colon\D\to\D$ associated with the configuration $(\Omega_0,\gamma)$ is hyperbolic. Since $\Omega_0$ contains $\Omega$, Lemma \ref{lm:comparison principle} implies that $\phi$ is also hyperbolic; a contradiction. Therefore, $\Omega$ contains a wide horizontal corridor, say $A$. To prove the $\Omega$-equivalence of $\gamma $ and a half-line, we consider two cases:\\
	Assume, first, that $\mathrm{dist}(n,\partial\Omega)\to+\infty$ as $n\to+\infty$.\\
	In this case, we have that $\bigcup_{k\in\N}\left(\Omega-k\right)=\C$. Hence, for any compact set $K\subset\C$, there exists some $n_0\in\N$ so that $K+n_0\subset\Omega$. Fix some $a\in A$ and let $y_0\in\R$ be such that 
	\[
	y_0>\max\left\{\lvert\Im a\rvert,\,\max\{\lvert\Im \gamma(t)\rvert\colon t\geq0\right\}\}.
	\]
	For the rectangle $R=[-1,1]\times[-y_0,y_0]$, we can find $n_0\in\N$ so that $R+n\subset \Omega$ for all $n\geq n_0$. So, $[\gamma]$ and $\{a+t\colon t\geq0\}$ are eventually contained in the half-strip $\bigcup_{n\geq n_0}\left( R+n\right)\subset\Omega$, which implies that they are homotopic in $\Omega$ and thus $\Omega$-equivalent.\\
	Next, consider the case where $\mathrm{dist}(n,\partial\Omega)<M$, for some $M>0$ and all $n\in\N$.\\
	We assume, without loss of generality, that for the wide horizontal corridor $A$, the set $\{\Im a\colon a\in A\}$ is unbounded above. Moreover, since any intersecting union of wide horizontal corridors is still a wide horizontal corridor, we can assume that $A$ is the union of all wide horizontal corridors contained in $\Omega$ that are unbounded above. Since we are assuming that $\mathrm{dist}(n,\partial\Omega)$ is bounded above, there exists some $y_A\in\R$ so that $A\subset \{z\in\C\colon \Im z> y_A\}$. Moreover, $\C\setminus \Omega$ contains a sequence $\{x_0+k+i y_A\colon k\in\Z\}$, for some $x_0\in \R$. \\
\underline{Case 1:} Suppose that, in addition to $A$, $\Omega$ contains another wide horizontal corridor $\hat{A}$ for which $\{\Im \hat{a}\colon \hat{a}\in\hat{A}\}$ is unbounded below. Just like before, we assume that $\hat{A}$ is the union of all such wide horizontal corridors contained in $\Omega$ and there exists $y_{\hat{A}}\leq y_A$ so that $\hat{A}\subset\{z\in\C\colon \Im z <y_{\hat{A}}\}$ and $\C\setminus \Omega$ contains a sequence $\{x_1+k+iy_{\hat{A}}\colon k\in\Z\}$, for some $x_1\in\R$. Consider the hyperbolic domain $\Omega_1=\C\setminus\left(\{x_0+k+i y_A\colon k\in\Z\}\cup\{x_1+k+iy_{\hat{A}}\colon k\in\Z\}\right)$, which satisfies $\Omega_1+1=\Omega_1$ and $\Omega\subset\Omega_1$. We note that we may have $x_0=x_1$ and $y_A=y_{\hat{A}}$.\\
Let $y_\gamma^+=\max\{\Im \gamma(t)\colon t\geq0\}$ and define $y^+=\max\{y_A,y_\gamma^+\}$. Similarly, $y_\gamma^-=\min\{\Im \gamma(t)\colon t\geq0\}$ and $y^-=\min\{y_\gamma^-,y_{\hat{A}}\}$. Define the half-lines $\alpha(t)=a+t$, $t\geq0$ for some $a\in A$ and $\hat{\alpha}(t)=\hat{a}+t$, $t\geq0$ for some $\hat{a}\in \hat{A}$. Our goal in this first case is to show that $\gamma$ is $\Omega$-equivalent to either $\alpha$ or $\hat{\alpha}$.\\
Suppose that $\gamma$ is not $\Omega$-equivalent to any of $\alpha$ and $\hat{\alpha}$. We are going to reach a contradiction by showing that $\inf_{z\in\D}s_\phi(z)>0,$ which contradicts Proposition \ref{prop:hyperbolic step characterization} and the fact that $\phi$ is parabolic. Take $z_0\in\D$ and write $w_0=p(z_0)$.\\
\underline{Case 1a:} $w_0\in\{z\in\C\colon \Im z >y^++1\}$.\\
Note that, by construction, the half-plane $\{z\in\C\colon \Im z>y^+\}$ is contained in the domain $\Omega_1$. For the point $z_0$, we can construct curves $\eta_n\colon[0,1]\to\Omega$ satisfying $\eta_{n+1}=\eta_n+1$, such that the curve $\eta=\eta_1\dotplus\eta_2\dotplus\cdots$ is $\Omega$-equivalent to $\gamma$, and each $\eta_n$ has a lift $\widetilde{\eta}_n$ under $p$, that joins $\phi_{n-1}(z_0)$ and $\phi_n(z_0)$ (see Remark \ref{rem:curves with different starting points}). Since we are assuming that $\gamma$ is not $\Omega$-equivalent to $\alpha$, by transitivity, we have that $\eta$ is not $\Omega$-equivalent to $\alpha$ either. Let $\eta_n^*$ be the unique hyperbolic geodesic of $\Omega$ that is homotopic to $\eta_n$. We claim that $[\eta_n^*]$ intersects the line $\left\{z\in\C\colon \Im z =y^++\tfrac{1}{2}\right\}$, for all $n\in\N$. Assume, towards a contradiction, that $[\eta_{n_0}^*]\subset \left\{z\in\C\colon \Im z >y^++\tfrac{1}{2}\right\}$ for some $n_0$. If $H_{n_0}\colon[0,1]\times[0,1]\to\Omega$ is the homotopy between $\eta_{n_0}^*$ and $\eta_{n_0}$, then the function $H_{n_0+1}(s,t)\vcentcolon=H_{n_0}(s,t)+1$ is a homotopy between $\eta_{n_0+1}$ and $\eta_{n_0}^*+1$ in $\Omega$. Thus, by induction, $\eta_{n_0+k}$ and $\eta_{n_0}^*+k_0$ are homotopic in $\Omega$, for any $k\in\N$. Due to our hypothesis, we have that $[\eta^*_{n_0}+k]\subset \left\{z\in\C\colon \Im z >y^++\tfrac{1}{2}\right\}$ for all $k\in\N$. So, there exists some $k_0\in\N$ such that $[\eta^*_{n_0}+k]\subset A$, for all $k\geq k_0$. Consider
$\eta^*\vcentcolon= (\eta_{n_0}^*+k_0)\dotplus (\eta^*_{n_0}+k_0+1)\dotplus\cdots$, which is a curve in $A$ landing at $\infty$. Therefore, $\eta^*$ is $A$-equivalent, and so also $\Omega$-equivalent, to $\alpha$. But, since each $\eta^*_{n_0+k}$ is homotopic to $\eta_{n_0+k}$ in $\Omega$, we have that the curves  $\eta$, $\eta^*$ and $\alpha$ are all $\Omega$-equivalent; a contradiction. This proves our claim.\\
Let us write $\widetilde{\eta^*_n}$ for the unique lift of $\eta^*_n$ under $p$, that joins $\phi_{n-1}(z_0)$ and $\phi_n(z_0)$. Such a lift exists because $\eta^*_n$ is homotopic to $\eta_n$ in $\Omega$ (see Lemma \ref{lm:homotopic curves}). Then, for all $n\in\N$,
\begin{align}
d_\D(\phi_{n-1}(z_0),&\phi_n(z_0))= \ell_\D(\widetilde{\eta^*_n})=\ell_{\Omega}(\eta^*_n)\geq \ell_{\Omega_1}(\eta^*_n) \nonumber\\
		&\geq d_{\Omega_1}\left(w_0+n, \left\{z\in\C\colon \Im z = y^++\tfrac{1}{2}\right\}\right)\nonumber\\
		&=d_{\Omega_1}\left(w_0, \left\{z\in\C\colon \Im z = y^++\tfrac{1}{2}\right\}\right)\nonumber\\
		&\geq \inf_{z,w} d_{\Omega_1}(z,w)=\vcentcolon C_1,\label{eq:parabolicity eq3}
\end{align}
where the infimum is taken over all $z\in\left\{z\in\C\colon \Im z = y^++1\right\}$ and all $w\in\left\{z\in\C\colon \Im z = y^++\tfrac{1}{2}\right\}$. Note that $C_1$ is independent of $z_0$ and $n$, and because $\Omega_1+1=\Omega_1$, the infimum is in fact a minimum. So, $s_\phi(z_0)\geq C_1>0$.\\
\underline{Case 1b:} $w_0\in\{z\in\C\colon \Im z <y^--1\}$.\\
Following arguments similar to those in Case 1a, but with $A$ and $\alpha$ replaced with $\hat{A}$ and $\hat{\alpha}$,  we can show that 
\[
d_\D(\phi_{n-1}(z_0),\phi_n(z_0))\geq \inf_{z,w} d_{\Omega_1}(z,w)=\vcentcolon C_2,
\]
where the infimum is taken over all $z\in \left\{z\in\C\colon \Im z = y^--1\right\}$ and $w\in\left\{z\in\C\colon \Im z = y^--\tfrac{1}{2}\right\}$. This implies that $s_\phi(z_0)\geq C_2>0$.\\
\underline{Case 1c:} $w_0\in\{z\in\C\colon \Im z \in[y^--1,y^++1]\}$.\\
In this case we have that 
\begin{align}
d_\D(\phi_{n-1}(z_0),\phi_n(z_0))&\geq d_\Omega(w_0+n-1,w_0+n)\geq d_{\Omega_1}(w_0+n-1,w_0+n)\nonumber\\
		&=d_{\Omega_1}(w_0,w_0+1)\nonumber\\
		&=d_{\Omega_1}(w_0-\lceil \Re w_0 \rceil,w_0-\lceil \Re w_0 \rceil +1)\label{eq:parabolicity eq4},
\end{align}
where $\lceil \cdot \rceil$ denotes the ceiling of a real number. The points $w_0-\lceil \Re w_0 \rceil$ and $w_0-\lceil \Re w_0 \rceil +1$ lie in the rectangle $R=[-1,1]\times [y^--1,y^++1]$, therefore \eqref{eq:parabolicity eq4} implies 
\[
s_\phi(z_0)\geq \inf_{w\in R\cap\Omega_1}d_{\Omega_1}(w,w+1)=\vcentcolon C_3>0.
\]
Compiling the results in cases 1a,1b and 1c, we obtain that 
\[
\inf_{z\in\D}s_\phi(z)\geq \min\{C_1,C_2,C_3\}>0,
\]
as required. This concludes Case 1.\\
\underline{Case 2:} We now assume that $\Omega$ does not contain any wide horizontal corridor whose imaginary part is unbounded below. We have to show that $\gamma$ is $\Omega$-equivalent to $\alpha$. Assuming otherwise, we argue similarly to Case 1. Let $y^+$ be just like before. Since $\Omega$ does not contain any lower wide horizontal corridor, there exists some $w_1\in\C\setminus\Omega$ such that $w_1+k\in\C\setminus\Omega$, for all $k\in\Z$, and $\Im w_1<y_\gamma^-$. In this case we define $y^-=\Im w_1$ and consider the domain $\Omega_2=\C\setminus \{w_1+k\colon k\in\Z\}$. We will show that $\inf_{z\in\D}s_\phi(z)>0$. Let $z_0\in\D$ and write $w_0=p(z_0)$. If $w_0$ lies in the half-plane $\{z\in\C\colon \Im z>y^++1\}$ or the strip $\{z\in\C\colon [y^--1,y^++1]\}$, arguments almost identical to those presented in Cases 1a and 1c, respectively, show that $s_\phi(z_0)\geq C_4$, for some constant $C_4>0$.\\
Suppose that $w_0\in\{z\in\C\colon \Im z <y^--1\}$. Again, we construct the curve $\eta\vcentcolon=\eta_1\dotplus\eta_2\dotplus\cdots$, which is $\Omega$-equivalent to $\gamma$ and let $\eta^*_n$ be the unique geodesic of $\Omega$ in the homotopy class of $\eta_n$. We claim that $[\eta^*_n]$ intersects the half-line $\left\{z\in\C\colon \Im z =y^--\tfrac{1}{2}\right\}$. Assume that $[\eta^*_{n_0}]\subset \left\{z\in\C\colon \Im z <y^--\tfrac{1}{2}\right\}$. Then, if $\eta^*=\eta^*_{n_0}\dotplus(\eta^*_{n_0}+1)\dotplus\cdots$, we can work as we did in Case 1a in order to show that the curves $\eta^*$, $\eta$ and $\gamma$ are $\Omega$-equivalent, and therefore $\eta^*$ is $\Omega_2$-equivalent to $\gamma$. This contradicts Lemma \ref{lm:winding number argument}.\\
So, if $\widetilde{\eta^*_n}$ is the unique lift of $\eta^*_n$ that joins $\phi_{n-1}(z_0)$ and $\phi_n(z_0)$, for all $n\in\N$ we have that 
\begin{align}
d_\D(\phi_{n-1}(z_0&),\phi_n(z_0))= \ell_\D(\widetilde{\eta^*_n})= \ell_{\Omega}(\eta^*_n)\geq \ell_{\Omega_2}(\eta^*_n) \nonumber\\
		&\geq d_{\Omega_2}\left(w_0+n, \left\{z\in\C\colon \Im z = y^--\tfrac{1}{2}\right\}\right)\nonumber\\
		&=d_{\Omega_2}\left(w_0, \left\{z\in\C\colon \Im z = y^--\tfrac{1}{2}\right\}\right)\nonumber\\
		&\geq \inf_{z,w} d_{\Omega_2}(z,w),\label{eq:parabolicity eq5}
\end{align}
where the infimum is taken over all $z\in \left\{z\in\C\colon \Im z = y^--1\right\}$ and $w\in\left\{z\in\C\colon \Im z = y^--\tfrac{1}{2}\right\}$. Hence, in Case 2 we have that $\inf_{z_0\in\D}s_\phi(z_0)>0$ and the proof of the proposition is complete.
\end{proof}

\section{Inner or non-inner?}\label{sec:innerness}

In this section we study whether the non-elliptic map $\phi$ is inner and establish Theorem \ref{th:inner}. Throughout this section, we assume that $\Omega\subsetneq \C$ is a Koenigs-type domain with $0\in\Omega$, $p\colon\D\to\Omega$ is the unique universal covering map with $p(0)=0$ and $p'(0)>0$, $\gamma$ is the curve constructed in Section \ref{sec:parabolicity} and $\phi$ is the non-elliptic self-map associated with the configuration $(\Omega,\gamma)$. Also, we write $G$ for the group of deck transformations of $p$.

We start by recalling certain standard tools from potential theory, most of which can be found in \cite{Ransford}. For a domain $D\subset \C$ with non-polar boundary and a Borel set $B\subset\partial D$, the generalized Dirichlet problem with initial data $\chi_B$
\begin{equation*}
	\begin{cases*}
		\Delta u=0 \quad \text{in }D\\
		u=\chi_B \quad \text{on }\partial D.
	\end{cases*}
\end{equation*}
has a unique solution called the \emph{harmonic measure of $B$ with respect to $D$}, which will be denoted by $\omega(z,B,D)$, $z\in D$.

The \emph{regular points} of $\partial D$ are the points where the solution of the generalised Dirichlet problem is ``well-behaved" (see \cite[Sections 4.1, 4.2]{Ransford} for more information). They are characterized by Wiener's Criterion \cite[Theorem 5.4.1]{Ransford}, which roughly states that $\xi\in\partial D$ is regular if a substantial part of $\partial D\setminus\{\xi\}$ accumulates at $\xi$.

Of particular interest to us is the behaviour of the harmonic measure around regular points, stated below.

\begin{lm}[{\cite[Theorem 4.3.4]{Ransford}}]\label{lm:harmonic measure at regular point}
Let $D\subset \C$ be a domain with non-polar boundary and let $B\subset\partial D$ be a Borel set. If $\xi\in B$ is a regular point that lies outside the relative boundary of $B$ in $\partial D$, then
\[
\lim_{z\to\xi}\omega(z,B,D)=1.
\]
\end{lm}

It is known that the harmonic measure is a conformally invariant quantity. This invariance property was generalized to universal covering maps by Pruss in \cite{Pruss}, under some integrability assumptions. When applied to our setting, Pruss' result yields the following.

\begin{lm}\label{lm:pruss}
	 Suppose that $\Omega$ is a Koenigs-type domain with non-polar boundary such that $0\in \Omega$. Let $p\vcentcolon\D\to \Omega$ be a universal covering map fixing the origin. For any Borel set $B\subseteq\partial\Omega$,
	 \begin{equation}\label{eq:Pruss}
	 	\omega(0,B,\Omega)=\omega(0,(p^{*})^{-1}(B),\D).
	 \end{equation}
\end{lm}

\begin{proof}
In \cite[Proposition 2.1]{Pruss}, equation \eqref{eq:Pruss} was shown to be true for any hyperbolic domain $\Omega$ (not necessarily Koenigs-type) under the additional assumption that $p$ lies in a Hardy space $H^r$, for some $r>0$. For Koenigs-type domains with non-polar boundary, \cite[Theorem 1.1]{CCZKRP} shows that $p\in H^r$ for some $r\in(0,\tfrac{1}{2}]$.
\end{proof}

When working in the unit disc, the harmonic measure can be computed explicitly and is given by the formula 
\begin{equation}\label{eq:harmonic measure unit disc}
	\omega(0,B,\D)=\frac{\lvert B\rvert}{2\pi},
\end{equation}
where $B\subseteq\partial\D$ is a Borel set and $\lvert B \rvert$ denotes the Lebesgue arc-length measure on $\partial\D$.

In this setting, we also have the next estimate known as \textit{L\"{o}wner's Lemma} (see \cite[Proposition 4.15]{Pommerenke}). Let us note that for a holomorphic $f\colon\D\to\D$, we use $f^*(\zeta)$ to denote the radial limits $\angle\lim_{r\to1^-}f(r\zeta)$ which exist for Lebesgue-almost every $\zeta\in\partial\D$, due to a theorem of Fatou. 
\begin{prop}\label{prop:loewner}
	Let $f\vcentcolon\D\to\D$ be holomorphic. Suppose that $E\subseteq\partial\D$ is a Borel set such that $f^{*}(E)$ is a well-defined Borel subset of $\partial\D$. Then
	\begin{equation*}
		\omega(z,E,\D)\le\omega(f(z),f^{*}(E),\D), \quad\text{for all }z\in\D.
	\end{equation*}
\end{prop}

Given a domain $D$ with non-polar boundary, a Borel $B\subseteq\partial D$ and two points $z,w\in D$, there exists a positive constant $C$, depending on $z,w$ and $D$ but not on $B$, such that
\begin{equation}\label{eq:harnack}
	\omega(z,B,D)\le C\ \omega(w,B,D).
\end{equation}
This estimate is called \emph{Harnack's Inequality} and can be found in \cite[Corollary 4.3.5]{Ransford}.

Before proceeding with the proof of Theorem \ref{th:inner}, we state \cite[Theorem 8.1]{zoo} that was mentioned in the Introduction. 

\begin{theorem}\label{th:zoo}
Let $\phi\colon\D\to\D$ be the holomorphic function associated with the configuration $(\Omega,\gamma)$. If $\C\setminus\Omega$ is polar, then $\phi$ is inner. 
\end{theorem}

\begin{proof}[Proof of Theorem \ref{th:inner}] 	
(1)$\implies$(2): Suppose that $\phi$ is non-inner. Then, by definition, there exists a set $E\subseteq\partial\D$ with positive Lebesgue measure such that $\lvert\phi^{*}(\zeta)\rvert< 1$, for all $\zeta\in E$. In addition, by Theorem \ref{th:zoo}, the set $\C\setminus\Omega$ is non-polar and so neither is $\partial\Omega$. Therefore, the conical limit set $\Lambda_c(G)$ has zero Lebesgue measure and $p$ has radial limits Lebesgue-almost everywhere in $\partial\D$, by Theorem \ref{th:Hopf-Tsuji-Sullivan}. So, by excluding a set of measure zero if necessary, we may assume that $E\cap\Lambda_c(G)=\emptyset$ and $p^{*}(\zeta)$ exists for all $\zeta\in E$. We can now use Theorem \ref{th:FJ escaping points} to deduce that the set $B\vcentcolon=p^{*}(E)$ is well-defined and contained in $\partial\Omega$. \cite[Proposition 6.6]{Pommerenke} tells us that, by passing to a subset of $E$, we can assume that $E$ and $B$ are closed. So applying Lemma \ref{lm:pruss}, \eqref{eq:harmonic measure unit disc} and using the inclusion $E\subset(p^*)^{-1}(p^{*}(E))$, we have
	\begin{align}\label{eq:innerness 1}
		0<\frac{\lvert E\rvert}{2\pi}&=\omega(0,E,\D)\le\omega(0,(p^*)^{-1}(p^{*}(E)),\Omega)\nonumber\\
		&=\omega(0,p^*(E),\Omega)=\omega(0,B,\Omega).
	\end{align}
We now prove that $B+1\subset\Omega$. For any $r\in(0,1)$ and all $\zeta\in E$, we have $p(\phi(r\zeta))=p(r\zeta)+1$. Taking limits as $r\to1^-$ yields
\begin{equation}\label{eq:innerness 2}
	p(\phi^{*}(\zeta))=p^{*}(\zeta)+1.
\end{equation}
Note that both limits above exist since, by construction, both $\phi$ and $p$ extend radially to $E\subset\partial\D$, while $\lim_{r\to1}\phi(r\zeta)=\phi^{*}(\zeta)\in\D$. As a result, $B+1=p^*(E)+1=p(\phi^{*}(E))\subset\Omega$.\\
(2)$\implies$(1): We assume that there exists a Borel set $B\subseteq\partial\Omega$ such that $B+1\subset\Omega$ and $\omega(0,B,\Omega)>0$. Consequently, $B$ cannot be polar (see \cite[Theorem 4.3.6]{Ransford}) and so neither is $\partial\Omega$. Again by Theorem \ref{th:Hopf-Tsuji-Sullivan}, we get that $\lvert\Lambda_c(G)\rvert=0$ and $p^{*}$ exists Lebesgue-almost everywhere on $\partial\D$. So, by ignoring a set of zero measure if necessary, we can consider the set $E\vcentcolon=(p^{*})^{-1}(B)$. Using Lemma \ref{lm:pruss} and \eqref{eq:harmonic measure unit disc}, we get
\begin{equation}\label{eq:innerness 3}
	\frac{\lvert E\rvert}{2\pi}=\omega(0,E,\D)=\omega(0,B,\Omega)>0.
\end{equation}
Aiming towards a contradiction, we assume that $\phi$ is inner. Then, by ignoring a set of Lebesgue measure zero if necessary, $\phi^{*}(E)\subset\partial\D$, because $E$ has positive Lebesgue measure. By \cite[Proposition 6.6]{Pommerenke}, we can pass to a subset of $E$ in order to assume that the sets $E$ and $\phi^*(E)$ are closed. Returning to \eqref{eq:innerness 3} and using Proposition \ref{prop:loewner}, we obtain
\begin{equation*}
	0<\omega(0,E,\D)\le\omega(\phi(0),\phi^{*}(E),\D)\le  C\ \omega(0,\phi^{*}(E),\D)=C\ \frac{\lvert\phi^{*}(E)\rvert}{2\pi},
\end{equation*}
for some positive constant derived by Harnack's Inequality \eqref{eq:harnack}. Hence, both sets $E$ and $\phi^{*}(E)$ have positive Lebesgue measure, and since $\Lambda_c(G)$ has zero measure, we may assume that $E\cap\Lambda_c(G)=\phi^{*}(E)\cap\Lambda_c(G)=\emptyset$. Using Theorem \ref{th:FJ escaping points}, we get that $p^{*}(\phi^{*}(\zeta))\in\hat{\partial}\Omega$, for all $\zeta\in E$. Working as in \eqref{eq:innerness 2}, we show that
\begin{equation*}
	p^{*}(\phi^{*}(\zeta))=p^{*}(\zeta)+1, \quad \text{for all }\zeta\in E.
\end{equation*}
But the left-hand side lies in $\hat{\partial}\Omega$, while the right-hand side belongs to $B+1\subset\Omega$, and we have reached a contradiction.\\
(2)$\implies$(3): Suppose that there exists a Borel set $B\subseteq\partial\Omega$ such that $B+1\subset\Omega$ and $\omega(0,B,\Omega)>0$. By \cite[Theorem 4.3.6]{Ransford}, $B$ is non-polar, and so Kellogg's Theorem \cite[Theorem 4.2.5]{Ransford} implies that $B$ contains a regular point $\xi$. Since $\xi+1\in B+1\subset\Omega$, we are done.\\
(3)$\implies$(2): Assume that there exists a regular point $\xi\in\partial\Omega$ such that $\xi+1\in\Omega$. Let $D$ be a Euclidean disc centred at $\xi+1$ with $D\subset\Omega$, and write $B\vcentcolon=(D-1)\cap\partial\Omega\neq\emptyset$. By \cite[Theorem 4.2.3]{Ransford}, $B$ is non-polar. Note that $\xi$ is a regular point which lies outside the relative boundary of $B$ in $\partial\Omega$. Hence, Lemma \ref{lm:harmonic measure at regular point} implies that $\lim_{z\to\xi}\omega(z,B,\Omega)=1$. We therefore have that $\omega(z,B,\Omega)>0$ for $z\in\Omega$ sufficiently close to $\xi$. Applying Harnack's Inequality \eqref{eq:harnack}, we also obtain that $\omega(0,B,\Omega)>0$. Finally, by construction $B$ is Borel and $B+1\subset\Omega$, so the proof is complete.
\end{proof}

\begin{rem}\label{rem:differences between type and innerness} Recall that in Theorem \ref{TH:PARABOLICITY}, it was necessary to employ the fundamental group of $\Omega$ in order to characterize the type of the function $\phi$. Theorem \ref{th:inner}, on the other hand, shows that the innerness of $\phi$ is solely characterized by the shape of $\Omega$. This shows that for a given Koenigs-type domain, either all lifts of the translation $z\mapsto z+1$ are inner or none of them is, regardless of their type.
\end{rem}

When restricted to a specific class of Koenigs-type domains we can show that the inverse of Theorem \ref{th:zoo} also holds.

\begin{cor}
	Suppose that $\Omega$ satisfies $\lim_{n\to+\infty}\mathrm{dist}(z_0+n,\partial\Omega)=+\infty$, for some $z_0\in\Omega$. Then, $\phi$ is inner if and only if $\C\setminus\Omega$ has zero logarithmic capacity.
\end{cor}
\begin{proof}
	The reverse implication is Theorem \ref{th:zoo}. For the direct implication, suppose that $\phi$ is inner and assume that $\C\setminus\Omega$ has positive logarithmic capacity. Then $\partial\Omega$ also has positive logarithmic capacity and thus $\Omega$ supports a harmonic measure. Consequently, there exists a compact Borel set $B\subset\partial\Omega$ that satisfies $\omega(0,B,\partial\Omega)>0$. The fact that $\lim_{n\to+\infty}\textup{dist}(z_0+n,\partial\Omega)=+\infty$, implies that $\bigcup_{n\in\N}\left(\Omega-n\right)=\C$. So, since $B$ is compact, there exists some $k\in\N$ so that $B+k\subset\Omega$. Therefore, we can find another Borel set $B'\subset \partial\Omega$ with $\omega(0,B',\Omega)>0$ such that $B'+1\subset\Omega$. Theorem \ref{th:inner} then implies that $\phi$ is non-inner and we reach a contradiction.
\end{proof}

\section{Backward dynamics}\label{sec:backward}

As usual, $\phi$ is the non-elliptic map associated with the configuration $(\Omega,\gamma)$, whose Denjoy--Wolff point is $\tau\in\partial\D$ and $p\colon\D\to\Omega$ is the unique universal covering map with $p(0)=0$ and $p'(0)>0$. For simplicity, and in accordance with \cite{Poggi, Poggi2}, we use the abbreviations \emph{BIS} and \emph{BISBS} for backward iteration sequences and backward iteration sequences of bounded step, respectively. 

Recall that if $\{z_n\}_{n\ge0}$ is a BIS for $\phi$, then
\begin{equation}\label{eq:backward orbit inside omega}
	p(z_n)=p(z_0)-n, \quad \text{for all }n\in\N\cup\{0\}.
\end{equation}

Our first result of this section characterizes the existence of BIS's and whether they have bounded step. Recall that $\ell(\eta)$ denotes the Euclidean length of a rectifiable curve in $\C$. 

\begin{theorem}\label{thm:BISBS}
	Let $z_0\in\D$ and consider the curve $\eta_1\colon[0,1]\to\Omega$ with $\eta_1(t)=p(t\phi(z_0)+(1-t)z_0)$.
	\begin{enumerate}
		\item The point $z_0$ is the starting point of a BIS for $\phi$ if and only if there exist curves $\delta_n\vcentcolon[0,1]\to\Omega$, $n\in\N\cup\{0\}$, with $\delta_n(0)=p(z_0)-n$ and $\delta_n(1)=p(z_0)-n-1$, such that for each $n\in\N$, $\delta_n+1$ is homotopic to $\delta_{n-1}$ in $\Omega$, and $\delta_0+1$ is homotopic to $\eta_1$ in $\Omega$.
		\item Suppose that $z_0$ is the starting point of a BIS for $\phi$. This BIS has bounded step if and only if the curves $\delta_n$ in \textnormal{(1)} can be chosen so that there exist constants $c,M>0$ such that $\textup{dist}([\delta_n],\partial\Omega)\ge c$ and $\ell(\delta_n)\le M$, for all $n\in\N\cup\{0\}$. 
	\end{enumerate}
	
\end{theorem}
\begin{proof}
	Let us write $w_0=p(z_0)$. We start by proving (1). For the direct implication, suppose that $\{z_n\}_{n\ge0}\subset\D$ is a BIS for $\phi$. For each $n\in\N\cup\{0\}$ let $\widetilde{\delta}_n\vcentcolon[0,1]\to\D$ be the hyperbolic geodesic of $\D$ with $\widetilde{\delta}_n(0)=z_n$ and $\widetilde{\delta}_n(1)=z_{n+1}$, and define $\delta_n=p\circ\widetilde{\delta}_n$. We show that these curves have the desired properties. First, note that $\delta_n(0)=p(\widetilde{\delta}_n(0))=p(z_n)=w_0-n$ and $\delta_n(1)=p(\widetilde{\delta}_n(1))=p(z_{n+1})=w_0-n-1$, for any $n\in\N\cup\{0\}$. Fix $n>0$. Since $\widetilde{\delta}_n$ joins $z_{n+1}$ and $z_n=\phi(z_{n+1})$, the curve $\phi\circ\widetilde{\delta}_n$ joins $z_n$ and $\phi(z_n)=z_{n-1}$. Therefore, $\phi\circ\widetilde{\delta}_n$ and $\widetilde{\delta}_{n-1}$ have the same endpoints. By Lemma \ref{lm:homotopic curves}, the curves $p\circ\phi\circ\widetilde{\delta}_n$ and $p\circ\widetilde{\delta}_{n-1}=\delta_{n-1}$ are homotopic in $\Omega$. But
	\begin{equation*}
		p\circ\phi\circ\widetilde{\delta}_n=p\circ\widetilde{\delta}_n+1=\delta_n+1,
	\end{equation*}
	and so $\delta_n+1$ is homotopic to $\delta_{n-1}$ in $\Omega$.	We now have to show that $\delta_0$ is homotopic to $\eta_1$. Let $\widetilde{\eta}_1\colon[0,1]\to\D$ with $\widetilde{\eta}_1(t)=t\phi(z_0)+(1-t)z_0$ be a parametrization of the Euclidean line segment joining $z_0$ and $\phi(z_0)$. Then $\eta_1=p\circ \widetilde{\eta}_1$. Arguing just like before, we have that the curves $\phi\circ\widetilde{\delta}_0$ and $\widetilde{\eta}_1$ have the same endpoints. This means that $p\circ\phi\circ\widetilde{\delta}_0$ and $p\circ\widetilde{\eta}_0=\eta_0$ are homotopic in $\Omega$, but
	\begin{equation*}
		p\circ\phi\circ\widetilde{\delta}_0=p\circ\widetilde{\delta}_0+1=\delta_0+1,
	\end{equation*}
	which gives the desired homotopy.\\	
	We proceed to the reverse implication; that is, we assume the existence of $\delta_n$ and show that there exists a BIS $\{z_n\}_{n\geq0}$ for $\phi$. Since the curve $\delta_0$ joins $w_0=p(z_0)$ and $w_0-1$, there exists a unique lift of $\delta_0$ under $p$ starting from $z_0$. Let $\widetilde{\delta}_0\vcentcolon[0,1]\to\D$ denote this lift and write $z_1\vcentcolon=\widetilde{\delta}_0(1)$ for its other endpoint. Consider the curve $\phi\circ\widetilde{\delta}_0$ which joins $\phi(z_0)$ and $\phi(z_1)$. By our hypothesis, $p\circ\phi\circ\widetilde{\delta}_0=p\circ\widetilde{\delta}_0+1=\delta_0+1$ is homotopic to $\eta_1$ in $\Omega$. So, by the homotopy lifting property (Lemma \ref{lm:homotopic curves}), the unique lift of $\eta_1$ ending at $\phi(z_0)\in p^{-1}(\{w_0+1\})$, say $\widetilde{\eta}_1$, is homotopic to $\phi\circ\widetilde{\delta}_0$. Since the other endpoint of $\widetilde{\eta}_1$ is $z_0$, we have that the endpoints of $\phi\circ\widetilde{\delta}_0$ are $z_0$ and $\phi(z_0)$. Hence, $\phi(z_1)=z_0$.\\	
	Because the curve $\delta_1$ joins $w_0-1$ and $w_0-2$, and $p(z_1)=w_0-1$, there exists a unique lift of $\delta_1$ under $p$ starting from $z_1$. Let $\widetilde{\delta}_1\vcentcolon[0,1]\to\D$ be this lift with $\widetilde{\delta}_1(0)=z_1$ and write $z_2\vcentcolon=\widetilde{\delta}_1(1)$. Following a similar procedure, the curve $\phi\circ\widetilde{\delta}_1$ joins $\phi(z_1)=z_0$ and $\phi(z_2)$. Moreover, $p\circ\phi\circ\widetilde{\delta}_1=p\circ\widetilde{\delta}_1+1=\delta_1+1$ is homotopic to $\delta_0$ by assumption. So, $\phi\circ\widetilde{\delta}_1$ and $\widetilde{\delta}_0$, are homotopic in $\D$, which yields that $\phi(z_2)=z_1$. Continuing inductively, we construct a sequence $\{z_n\}_{n\ge0}$ such that $\phi(z_{n+1})=z_n$; i.e. we can construct a BIS for $\phi$ starting from $z_0$.\\
	We now move on to the second part of the theorem. Assuming that $\{z_n\}_{\ge0}$ is a BIS for $\phi$, we characterize when it is a BISBS. Suppose that $\{z_n\}$ is a BISBS. Note that from part (1) of the proof, each $\delta_n$ can be chosen so that it has a lift $\widetilde{\delta}_n$ under $p$, which is the hyperbolic geodesic of $\D$ joining $z_n$ and $z_{n+1}$. We are going to prove that this choice of curves has the desired properties. Assume, towards a contradiction, that $\inf_n\mathrm{dist}([\delta_n],\partial\Omega)=0$. Then we can find sequences $\{\xi_{n_k}\}\subset\partial\Omega$ and $\{t_{n_k}\}\subset[0,1]$ such that
	\begin{equation}
		\lim_{k\to+\infty}\mathrm{dist}([\delta_{n_k}],\partial\Omega)=\lim_{k\to+\infty}\lvert \delta_{n_k}(t_{n_k})-\xi_{n_k}\rvert=0.
	\end{equation}	
	Since $\{z_n\}$ has bounded step, there exists some $s\in(0,+\infty)$ such that $d_{\D}(z_n,z_{n+1})\le s$, for all $n\in\N\cup\{0\}$. Using the facts that $\widetilde{\delta}_n$ are hyperbolic geodesics and that universal covering maps preserve hyperbolic lengths, we obtain
	\begin{equation}\label{eq:BISBS 1}
		s\geq d_{\D}(z_n,z_{n+1})=\ell_{\D}(\widetilde{\delta}_n)=\ell_{\Omega}(\delta_n).
	\end{equation}
	So,
	\begin{equation}\label{eq:BISBS 2}
		s\geq \ell_{\Omega}(\delta_{n_k})\ge \max\{d_{\Omega}(\delta_{n_k}(t_{n_k}),\delta_{n_k}(1)),\ d_\Omega(\delta_{n_k}(t_{n_k}),\delta_{n_k}(0))\}. 
	\end{equation}
	Recall that $\delta_{n_k}(0)-\delta_{n_k}(1)=w_0-n_k-(w_0-n_k-1)=1$. So, by passing to a subsequence, we can assume that one of the sequences $\{\xi_{n_k}-\delta_{n_k}(1)\}$ and $\{\xi_{n_k}-\delta_{n_k}(0)\}$ is bounded away from zero. Without loss of generality, suppose that $\{\xi_{n_k}-\delta_{n_k}(1)\}$ is bounded away from zero. Note that because $\xi_{n_k}\in\partial\Omega$ and $\Omega$ is a Koenigs-type domain, we have that $\Omega\subset\C\setminus\{\xi_{n_k}-1,\xi_{n_k}\}$. Setting $\C_{01}\vcentcolon=\C\setminus\{0,1\}$ and using the domain monotonicity property of the hyperbolic distance, we have
	\begin{align}\label{eq:BISBS 3}
	\notag	s\ge d_{\Omega}(\delta_{n_k}(t_{n_k}),\delta_{n_k}(1))&\ge d_{\C\setminus\{\xi_{n_k}-1,\xi_{n_k}\}}(\delta_{n_k}(t_{n_k}),\delta_{n_k}(1))\\
	&=d_{\C_{01}}(\delta_{n_k}(t_{n_k})-\xi_{n_k}+1,\delta_{n_k}(1)-\xi_{n_k}+1).
	\end{align}
	Observe that $T(z)=-z+1$ is a conformal automorphism of $\C_{01}$ and thus a hyperbolic isometry. So,
	\begin{equation}\label{eq:BISBS 4}
		d_{\C_{01}}(\delta_{n_k}(t_{n_k})-\xi_{n_k}+1,\delta_{n_k}(1)-\xi_{n_k}+1)=d_{\C_{01}}(\xi_{n_k}-\delta_{n_k}(t_{n_k}),\xi_{n_k}-\delta_{n_k}(1)).
	\end{equation}
	By assumption the sequence $\{\xi_{n_k}-\delta_{n_k}(t_{n_k})\}$ converges to zero, while $\{\xi_{n_k}-\delta_{n_k}(1)\}$ is bounded away from zero. So, Corollary \ref{cor:Hayman cor} (1) implies that
	\[
	\lim_{k\to+\infty}d_{\C_{01}}(\xi_{n_k}-\delta_{n_k}(t_{n_k}),\xi_{n_k}-\delta_{n_k}(1))=+\infty,
	\]
	which along with \eqref{eq:BISBS 4} contradicts \eqref{eq:BISBS 3}. Hence, $\inf_n\mathrm{dist}([\delta_n],\partial\Omega)>0$, as required.\\
	We now obtain an upper bound on the Euclidean lengths of $\delta_n$. Since $\Omega+n\subseteq\Omega$, for all $n\in\N$ and by \eqref{eq:BISBS 1}, we get
	\begin{equation}\label{eq:BISBS 5}
		s\ge\ell_{\Omega}(\delta_n)=\ell_{\Omega+n}(\delta_n+n)\ge\ell_{\Omega}(\delta_n+n), \quad \text{for all }n\in\N\cup\{0\}.
	\end{equation}
	We first show that 
	\begin{equation}\label{eq:BISBS 6}
	E\vcentcolon=\sup\{\lvert \delta_n(t)+n\rvert \colon t\in[0,1]\ \text{and}\ n\in \N\cup\{0\}\}<+\infty.
	\end{equation}
	Note that $\delta_n(0)+n= w_0-n+n=w_0$. So, inequality \eqref{eq:BISBS 5} implies that for all $t\in[0,1]$ and any $n\in\N\cup\{0\}$,
	\begin{equation}\label{eq:BISBS 7}
		s\ge \ell_{\Omega}(\delta_n+n)\ge d_{\Omega}(\delta_n(t)+n,\delta_n(0)+n)=d_{\Omega}(\delta_n(t)+n,w_0).
	\end{equation}
	Since $\Omega$ is a hyperbolic Koenigs-type domain, we can find $\xi\in\partial\Omega$ so that $\Omega\subset\C\setminus\{\xi,\xi-1\}$. Therefore, \eqref{eq:BISBS 7} and the domain monotonicity of the hyperbolic distance imply that for all $t\in[0,1]$ and any $n\in\N\cup\{0\}$,
	\begin{equation}\label{eq:BISBS 8}
		s\ge d_{\C\setminus\{\xi,\xi-1\}}(\delta_n(t)+n,w_0)=d_{\C_{01}}(\delta_n(t)+n-\xi+1,w_0-\xi+1).
	\end{equation}
	Thus, by Corollary \ref{cor:Hayman cor} (2), the sequence $\{\delta_n(t)+n-\xi+1\}$ has to be bounded. This proves \eqref{eq:BISBS 6}.\\
	Next, using the inclusion $\Omega\subset\C\setminus\{\xi-1,\xi\}$ mentioned above, we get that for all $t\in[0,1]$ and any $n\in\N\cup\{0\}$,
	\begin{equation}\label{eq:BISBS 9}
		\lambda_\Omega(\delta_n(t)+n)\ge \lambda_{\C\setminus\{\xi-1,\xi\}}(\delta_n(t)+n)= \lambda_{\C_{01}}(\delta_n(t)+n-\xi+1).
	\end{equation}
	From Theorem \ref{th:Hayman density estimate} we know that
	\begin{align}\label{eq:BISBS 10}
		\lambda_{\C_{01}}(\delta_n(t)+n&-\xi+1)\nonumber\\
		&\geq \frac{1}{2\lvert\delta_n(t)+n-\xi+1\rvert(\lvert\log\lvert \delta_n(t)+n-\xi+1\rvert\, \rvert+10\pi)}.
	 \end{align}
	Combining \eqref{eq:BISBS 6}, \eqref{eq:BISBS 9} and \eqref{eq:BISBS 10} yields a constant $c_0>0$, such that
	\begin{equation}\label{eq:BISBS 11}
		\lambda_{\Omega}(\delta_n(t)+n)\ge c_0,\quad\text{for all }t\in[0,1]\text{ and any }n\in\N\cup\{0\}.
	\end{equation}
	Applying \eqref{eq:BISBS 11} to \eqref{eq:BISBS 7}, we conclude that
	\begin{align*}
		s\ge\ell_\Omega(\delta_n+n)&=\int\limits_{0}^{1}\lambda_{\Omega}(\delta_n(t)+n)\lvert\delta_n'(t)\rvert dt\\
		&\ge c_0\int\limits_{0}^{1}\lvert\delta_n'(t)\rvert dt=c_0\, \ell(\delta_n). 
	\end{align*}
	Hence, $\ell(\delta_n)\le \tfrac{s}{c_0}$, for all $n\in\N\cup\{0\}$ and the proof of this implication is complete.\\	
	To end the proof, we assume that the curves $\delta_n$ can be chosen according to (2) and show that there exists a BISBS $\{z_n\}_{n\geq0}$ for $\phi$. The existence of a BIS $\{z_n\}_{n\geq0}$ is implied by part (1), so we just have to show that it has bounded step. From the proof of part (1), we can see that each $\delta_n$ has a lift $\widetilde{\delta}_n$ under $p$ which joins $z_n$ and $z_{n+1}$. Using our assumptions for $\delta_n$ and the estimate \eqref{eq:quasihyperbolic estimate} for the hyperbolic density, we have that for all $t\in[0,1]$ and any $n\in\N\cup\{0\}$,
	\begin{equation}\label{eq:BISBS 12}
		\lambda_\Omega(\delta_n(t))\le\frac{1}{\textup{dist}(\delta_n(t),\partial\Omega)}\le \frac{1}{c}.
	\end{equation}
	So, for any $n\in\N\cup\{0\}$,
	\begin{align*}
		d_{\D}(z_n,z_{n+1})&\leq \ell_\D(\widetilde{\delta}_n)=\ell_\Omega(\delta_n)=\int_0^1\lambda_\Omega(\delta_n(t))\lvert \delta_n'(t) \rvert dt\\
		&\leq \frac{1}{c}\int\limits_{0}^{1}\lvert\delta_n'(t)\rvert dt=\frac{\ell(\delta_n)}{c}\le\frac{M}{c},
	\end{align*}
	which completes the proof.
\end{proof}

The curve $\eta_1$ that appears in Theorem \ref{thm:BISBS} is exactly the curve that was used in Remark \ref{rem:curves with different starting points} in order to construct a curve in $\Omega$ that is equivalent to $\gamma$ and starts at some $w_0\in\Omega$ other than zero. Therefore the existence of a BIS heavily depends on the curve $\gamma$ that defines $\phi$, albeit in a more subtle way. The following example demonstrates this dependency.

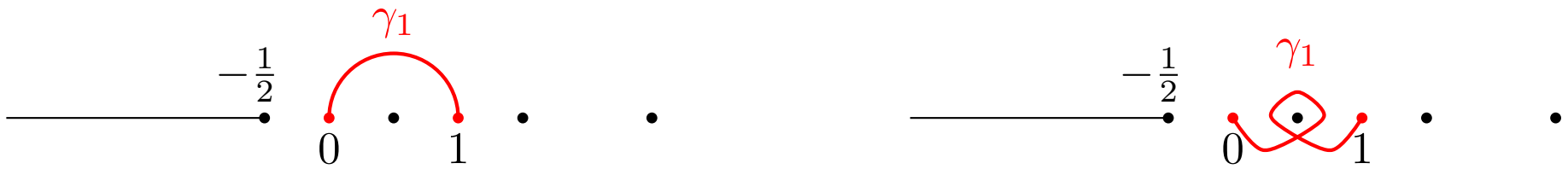
\begin{figure}[ht]
\begin{tikzpicture}

\begin{scope}[xshift=-3.5cm]
\draw (-4,0)--(-2,0);
\draw [fill=black] (-2,0) circle (1pt) node[above, xshift=-3.8pt] {$-\frac{1}{2}$};
\draw [fill=black] (-1,0) circle (1pt);
\draw [fill=black] (0,0) circle (1pt);
\draw [fill=black] (1,0) circle (1pt);

\draw [red, thick, line cap=round](-1.5,0) arc (180:0:0.5);
\draw [fill=red, red] (-1.5, 0) circle (1pt) node[below, black] {0};
\draw [fill=red, red] (-0.5, 0) circle (1pt) node[below, black] {1};
\node[above, red] at (-1,0.5) {$\gamma_1$};
\end{scope}

\begin{scope}[xshift=3.5cm]
\draw (-4,0)--(-2,0);
\draw [fill=black] (-2,0) circle (1pt) node[above, xshift=-3.8pt] {$-\frac{1}{2}$};
\draw [fill=black] (-1,0) circle (1pt);
\draw [fill=black] (0,0) circle (1pt);
\draw [fill=black] (1,0) circle (1pt);

\draw [fill=red, red] (-1.5, 0) circle (1pt) node[below, black] {0};
\draw [fill=red, red] (-.5, 0) circle (1pt) node[below, black] {1};

\draw[rounded corners=.2pt, thick, red, join=round] plot [smooth] coordinates {(-1.5,0) (-1.25,-.25) (-0.8,0) (-1,0.2) (-1.2,0) (-.75,-.25) (-0.5,0) };

\node[red] at (-1,0.5) {$\gamma_1$};
\end{scope}
\end{tikzpicture}
\pdftooltip{}{The domain $\Omega$ of Example \ref{ex:backward orbits for different gamma1} with two different choices for $\gamma_1$.}
\caption{The domain $\Omega$ of Example \ref{ex:backward orbits for different gamma1} with two different choices for $\gamma_1$.}
\label{fig:backward orbits for different gamma1}
\end{figure}

\begin{ex}\label{ex:backward orbits for different gamma1}
Consider the Koenigs-type domain 
\[
\Omega=\C\setminus\left((-\infty,-\tfrac{1}{2}]\cup\{\tfrac{1}{2}+n\colon n\in\N\cup\{0\}\}\right).
\]
(a) Suppose that $\gamma_1(t)=\tfrac{1}{2}+\tfrac{1}{2}e^{i(1-t)\pi}$, $t\in[0,1]$, so $\gamma$ is a concatenation of semicirlces (see Figure \ref{fig:backward orbits for different gamma1} on the left). Then a point $z_0\in\D$ is the starting point of a BIS for the non-elliptic $\phi$ associated with the configuration $(\Omega,\gamma)$ if and only if $p(z_0)\in \{z\in\C\colon \Im\,z>0\}$.\\
(b) Suppose that $\gamma_1\colon[0,1]\to\Omega$ is a curve joining 0 and 1, which winds once around the point $\tfrac{1}{2}$ (see Figure \ref{fig:backward orbits for different gamma1} on the right). Then the non-elliptic $\phi$ associated with the configuration $(\Omega,\gamma)$ does not have any BIS.
\end{ex}

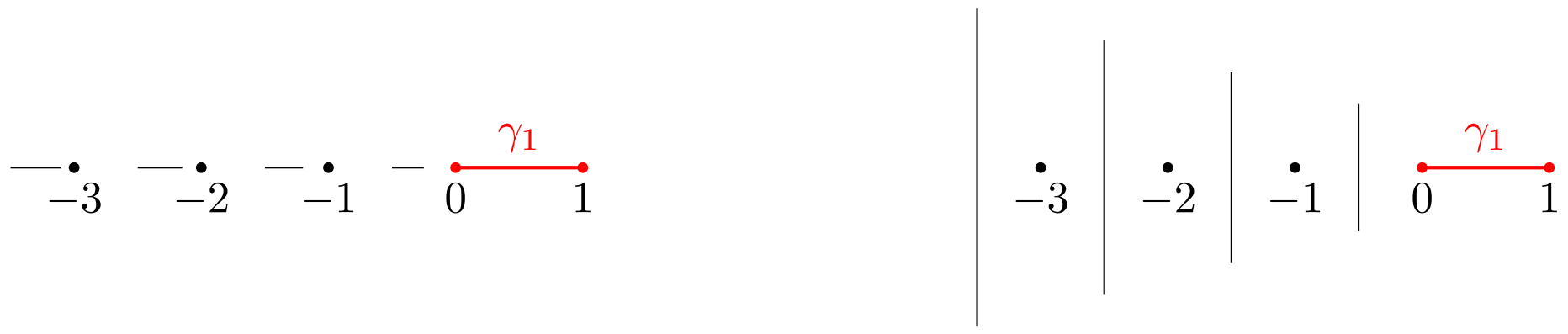
\begin{figure}[ht]
\centering
\begin{tikzpicture}
\begin{scope}[xshift=-3.8cm]
\draw (-.25,0) -- (-.5,0);
\draw (-1.2,0) -- (-1.5,0);
\draw (-2.15,0) -- (-2.5,0);
\draw (-3.1,0) -- (-3.5,0);

\draw[fill=black]  (-1, 0) circle (1pt) node[below, black] {$-1$};
\draw[fill=black]  (-2, 0) circle (1pt) node[below, black] {$-2$};
\draw[fill=black]  (-3, 0) circle (1pt) node[below, black] {$-3$};

\draw [red, thick, line cap=round](0,0)--(1,0);
\draw [fill=red, red] (0, 0) circle (1pt) node[below, black] {0};
\draw [fill=red, red] (1, 0) circle (1pt) node[below, black] {1};
\node[above, red] at (0.5,0) {$\gamma_1$};
\end{scope}

\begin{scope}[xshift=3.8cm]
\draw (-.5,0.5) -- (-.5,-0.5);
\draw (-1.5,.75) -- (-1.5,-0.75);
\draw (-2.5,1) -- (-2.5,-1);
\draw (-3.5,1.25) -- (-3.5,-1.25);

\draw[fill=black]  (-1, 0) circle (1pt) node[below, black] {$-1$};
\draw[fill=black]  (-2, 0) circle (1pt) node[below, black] {$-2$};
\draw[fill=black]  (-3, 0) circle (1pt) node[below, black] {$-3$};

\draw [red, thick, line cap=round](0,0)--(1,0);
\draw [fill=red, red] (0, 0) circle (1pt) node[below, black] {0};
\draw [fill=red, red] (1, 0) circle (1pt) node[below, black] {1};
\node[above, red] at (0.5,0) {$\gamma_1$};

\end{scope}
\end{tikzpicture}
\pdftooltip{}{The domains in Example \ref{ex:BISBS}.}
\caption{The domains in Example \ref{ex:BISBS}.}
\label{fig:BISBS}
\end{figure}

\begin{ex}\label{ex:BISBS}
To visualize the second part of Theorem \ref{thm:BISBS}, consider the following two cases:\\
(a) First, let $\Omega$ be the Koenigs-type domain obtained by removing horizontal line segments from $\C$ as shown in the left-hand side of Figure \ref{fig:BISBS}. These  segments get closer to the points $-n\in\Omega$, as $n\to+\infty$. Suppose that $\gamma_1$ is a line segment, and let $\phi$ denote the non-elliptic function associated with the configuration $(\Omega,\gamma)$. Then, by Theorem \ref{thm:BISBS} (1), every point $z_0\in\D$ is the starting point of a BIS for $\phi$. However, if $z_0\in\D$ is such that $\Im p(z_0)=0$, then the BIS starting from $z_0$ does not have bounded step, because the curves $\delta_n$  arising from Theorem \ref{thm:BISBS} (1) get asymptotically close to $\partial\Omega$.\\
(b) Next, let $\Omega$ be the Koenigs-type domain obtained by removing vertical line segments from $\C$ as shown in the right-hand side of Figure \ref{fig:BISBS}. The imaginary part of the segments is unbounded both above and below. Arguing as in part (a), we can see that every $z_0\in\D$ is the starting point of a BIS for $\phi$, but this BIS does not have bounded step because $\ell(\delta_n)\to+\infty$, as $n\to+\infty$. 
\end{ex}

We now discuss the convergence properties of BISBS's. To start with, any BIS of a non-elliptic map $\phi$ only accumulates at the boundary of the unit circle \cite[Proposition 4.9.3]{Abate}. Furthermore, a BISBS of $\phi$ necessarily converges to a boundary fixed point of $\phi$ \cite[Theorem 4.9.4]{Abate}. Of particular interest to us are BISBS's that converge to the Denjoy--Wolff point of $\phi$. It turns out that this can only happen for parabolic maps and any BISBS converging to the Denjoy--Wolff point does so tangentially \cite[Theorem 4.9.6]{Abate}. The formal statements of these assertions are collected in the next theorem.

\begin{theorem}\label{th:accumulation of BISBS}
Suppose that $\phi\colon\D\to\D$ is non-elliptic with Denjoy--Wolff point $\tau\in\partial\D$ and let $\{z_n\}_{n\geq0}\subset\D$ be a BISBS for $\phi$. Then, there exists a point $\sigma\in\partial\D$ with the following properties:
\begin{enumerate}
\item $z_n\to\sigma$, as $n\to+\infty$, and
\item $\angle\lim_{z\to\sigma}\phi(z)=\sigma$.
\end{enumerate}
Moreover, if $\sigma\neq\tau$ then $\{z_n\}$ converges non-tangentially, while if $\sigma=\tau$ then $\phi$ is parabolic and $\{z_n\}$ converges tangentially. 
\end{theorem}

Our next result provides a characterization for BISBS's that converge to the Denjoy--Wolff point of $\phi$, based on the geometry of $\Omega$. By a \emph{horizontal half-plane}, we mean a half-plane of the form $\{z\in\C\colon \Im\, z>a\}$ or $\{z\in\C\colon \Im\, z<a\}$, for some $a\in\R$.
	
	\begin{theorem}\label{thm:convergence of BISBS}
		Let $\{z_n\}_{n\ge0}$ be a BISBS for $\phi$ and let $\{\delta_n\}_{n\ge0}$ be the curves of Theorem \ref{thm:BISBS}. Define $\delta\vcentcolon=\delta_1\dotplus\delta_2\dotplus\cdots$. The BISBS $\{z_n\}_{n\ge0}$ converges to the Denjoy--Wolff point $\tau$ if and only if
		\begin{enumerate}
			\item $\Omega$ contains a horizontal half-plane $H$, and
			\item for some $\xi_0\in H$, the curves $\delta$, $\gamma$ and $\{\xi_0+t\colon t\geq0\}$ are all $\Omega$-equivalent.
		\end{enumerate}
	\end{theorem}
	\begin{proof}
		Write $w_0=p(z_0)$. Recall that $\delta_n\colon[0,1]\to\Omega$ satisfy $\delta_n(0)=w_0-n$ and $\delta_n(1)=w_0-n-1$. Also, each $\delta_n$ has a lift under $p$, say $\widetilde{\delta}_n\colon[0,1]\to\D$, that joins the points $z_n$ and $z_{n+1}$. It is easy to see that the curve $\widetilde{\delta}\vcentcolon=\widetilde{\delta}_1\dotplus \widetilde{\delta}_2\dotplus\cdots$ is the unique lift of $\delta$ starting from $z_0$. Because $\{z_n\}$ has bounded step, Theorem \ref{thm:BISBS} (2) implies that the curves $\delta_n$ can be chosen so that they are uniformly bounded away from $\partial\Omega$, and their Euclidean length is uniformly bounded above. These two properties imply that 
\begin{equation}\label{eq:convergence of BISBS eq1}
\lim_{t\to+\infty}\delta(t)=\infty.
\end{equation}
		Suppose, first, that $\{z_n\}_{\ge0}$ converges to the Denjoy--Wolff point $\tau$. By \eqref{eq:convergence of BISBS eq1}, the curve $\delta$ lands at $\infty$, and so Theorem \ref{th:FJ landing} (2) implies that there exists a point $\zeta\in\partial\D$ such that $\widetilde{\delta}$ lands at $\zeta$. But $\{z_n\}\subset\widetilde{\delta}([0,+\infty))$ and, by assumption, $z_n\to\tau$, as $n\to+\infty$. So, $\widetilde{\delta}$ lands at $\tau$. Recall that the curve $\gamma$ also lands at $\infty$ and its unique lift $\widetilde{\gamma}$ starting from 0 lands at $\tau$ (see Section \ref{sec:parabolicity}). Again from Theorem \ref{th:FJ landing} (3), the curves $\gamma$ and $\delta$ are $\Omega$-equivalent.\\
To establish the existence of a horizontal half-plane in $\Omega$, note that because $\{w_0-n\}_{n\ge0}\subset\delta([0,+\infty))$ and the Euclidean length of each $\delta_n$ is uniformly bounded, \eqref{eq:convergence of BISBS eq1} implies that $\lim_{t\to+\infty}\mathrm{Re}\,\delta(t)=-\infty$ and there exists a constant $E>0$ such that $\lvert\mathrm{Im}\delta(t)\rvert\le E$. If $\Omega$ did not contain a horizontal half-plane, then there would exist a sequence $\{p_n\}\subset\C$ with $\{\Im p_n\}$ strictly increasing to $+\infty$, and a sequence $\{q_n\}\subset\C$ with $\{\Im q_n\}$ strictly decreasing to $-\infty$, so that
		\begin{equation*}
			\Omega\subset\C\setminus\bigcup_{n=1}^{+\infty}\left(\{p_n-k\vcentcolon k\in\N\}\cup\{q_n-k\vcentcolon k\in\N\}\right).
		\end{equation*}
	So, for some large $n_0\in\N$, we have that $\Im\,p_{n_0} >E>\Im\,\delta(t)$ and $\Im\, q_{n_0}<-E<\Im\,\delta(t)$, for any $t\geq0$. Recalling that $\lim_{t\to+\infty} \Re\,\gamma(t)=+\infty$, we can see that Lemma \ref{lm:gamma and gamma- not equivalent} is applicable to the domain $\Omega_1\vcentcolon= \C\setminus\left(\{p_{n_0}-k\vcentcolon k\in\N\}\cup\{q_{n_0}-k\vcentcolon k\in\N\}\right)$ and yields that $\delta$ and $\gamma$ are not $\Omega_1$-equivalent. This is a contradiction, because the two curves are $\Omega$-equivalent and $\Omega\subset\Omega_1$.\\		
		So, we conclude that $\Omega$ contains a horizontal half-plane $H$. Since $\phi$ has a BISBS that converges to its Denjoy--Wolff point, Theorem \ref{th:accumulation of BISBS} implies that it is parabolic. So, by Theorem \ref{TH:PARABOLICITY}, there exists a wide horizontal corridor $A\subset\Omega$ such that $\gamma$ is $\Omega$-equivalent to a half-line $\{a+t\colon t\geq0\}$, for some $a\in A$. In order to show that the curves $\gamma$ and $\delta$ are $\Omega$-equivalent to a half-line of $H$, it suffices to prove that $A$ and $H$ can be chosen so that $A\cap H\neq \emptyset$. We consider two cases:\\
		First, assume that $\mathrm{dist}(n,\partial\Omega)\to+\infty$, as $n\to+\infty$. Then $\bigcup_{n\in\N}\left(\Omega-n\right)=\C$. This implies that $A$ can be chosen so that the set $\{\Im\,a\colon a\in A\}$ is unbounded above and below, and we obtain the desired conclusion.\\
		Next, suppose that  there exists a constant $M>0$ so that $\mathrm{dist}(n,\partial\Omega)<M$, for all $n\in\N$. This means that there exists a point $\xi_0\in\C$ such that $\{\xi_0+k\colon k\in \Z\}\subset\C\setminus\Omega$. So the wide horizontal corridor $A$ is contained in one of the half-planes $\{z\in\C\colon \Im\, z>\Im\xi_0\}$ or $\{z\in\C\colon \Im\, z<\Im\xi_0\}$. Without loss of generality, we assume the former. Fix some $a\in A$ and let $\alpha(t)=a+t$, $t\geq0$. The curves $\gamma,\delta$ and $\alpha$ are all $\Omega$-equivalent. We have to show that $\Omega$ contains a half-plane of the form $\{z\in\C\colon \Im\, z> y_0\}$, for some $y_0\geq \Im\xi_0$. If this does not hold, then, arguing like before, we can find a point $\xi_1\in\C$ such that $\Im\xi_1>\max\{\Im\,a,\Im\xi_0\}$, $\Im\xi_1>\delta(t)$ for all $t\geq0$ and $\{\xi_1-n\colon n\in\N\}\subset\C\setminus \Omega$. Because $\Re\delta(t)$ converges to $-\infty$ as $t\to+\infty$, we can find some $k_0$ so that $\max\{\Re\delta(t)\colon t\geq0\}<\Re\xi_0+k_0$. Consider the domain 
		\[
		\Omega_2=\C\setminus\left(\{\xi_0+k\colon k\geq k_0\}\cup \{\xi_1-k\colon k\in\N\}\right),
		\]
		which contains $\Omega$. There exists a homeomorphism $g\colon\C\to\C$ that fixes the curves $\delta$ and $\alpha$, point-wise, fixes the set $\{\xi_1-k\colon k\in\N\}$, and maps the set $\{\xi_0+k\colon k\geq k_0\}$ to a set $\{\xi_2-k\colon k\in\N\}$, for some $\xi_2\in\C$ with $\Im\xi_2<\Im \delta(t),\Im \alpha(t)$ for all $t\geq0$. So,
		\[
		g\left(\Omega_2\right)= \C\setminus\left(\{\xi_2-k\colon k\in\N\}\cup \{\xi_1-k\colon k\in\N\}\right).
		\]
		Then, Lemma \ref{lm:gamma and gamma- not equivalent} implies that the curves $\delta$ and $\alpha$ are not $g\left(\Omega_2\right)$-equivalent. Since $g$ was a homeomorphism, $\delta$ and $\alpha$ are not $\Omega_2$-equivalent, which contradicts the fact that they are $\Omega$-equivalent. So, $\Omega$ contains the desired half-plane and this concludes the proof of the direct implication.\\
		We now move on to the converse. That is, we assume that $\{z_n\}_{n\geq0}$ is a BISBS for $\phi$ which satisfies conditions (1) and (2), and prove that $z_n\to\tau$ as $n\to+\infty$. Observe that under conditions (1) and (2), Theorem \ref{TH:PARABOLICITY} implies that $\phi$ is parabolic. Just like before, because $\delta$ lands at $\infty$, its unique lift $\widetilde{\delta}$, starting from $z_0$, lands at some $\sigma\in\partial\D$. So, $z_n\to\sigma$, as $n\to+\infty$. Our goal is to show that $\sigma=\tau$. Assume that $\sigma\neq\tau$. Then, by Theorem \ref{th:accumulation of BISBS}, the sequence $\{z_n\}$ converges to $\sigma$ non-tangentially. Reparametrize $\widetilde{\delta}$ so that $\widetilde{\delta}(n)=z_n$, for all $n\in\N\cup\{0\}$. Since the curves $\gamma$ and $\delta$ land at $\infty$ and their lifts $\widetilde{\gamma}$ and $\widetilde{\delta}$ land at $\tau$ and $\sigma$, respectively, Theorem \ref{th:FJ landing} (1) implies that the universal covering map $p$ satisfies $p(r\tau)\to\infty$ and $p(r\sigma)\to\infty$, as $r\to1^-$. Because $\infty$ is not an isolated boundary point of $\Omega$, Corollary \ref{cor:escaping point is not a fixed point} shows that $\tau$ and $\sigma$ cannot be fixed points of non-identity deck transformations of $p$.\\
		By assumption, we have that $\gamma$ and $\delta$ are $\Omega$-equivalent. So, Theorem \ref{th:FJ landing} (3) implies that there exists a deck transformation $g\neq\mathrm{Id}$ of $p$ such that $g(\sigma)=\tau$. The sequence $\{g(z_n)\}$ converges non-tangentially to $\tau$. Hence, $\{\phi\circ g(z_n)\}$ also converges to $\tau$. Because $\phi$ is a lift of a self-map of $\Omega$, \cite[Proposition 1.6.14 (iii)]{Abate} implies that there exists a deck transformation $g_1$ of $p$ such that $\phi\circ g = g_1\circ \phi$. Therefore, $\phi\circ g(z_n)= g_1\circ \phi(z_n)$. Taking limits as $n\to+\infty$ and recalling that $\phi(z_n)=z_{n-1}$, we obtain $\tau=g_1(\sigma)$. But, $\tau=g(\sigma)$ meaning that $\sigma$ is a fixed point for $g^{-1}\circ g_1$, which can only happen if $g=g_1$. We have shown that there exists a non-identity deck transformation $g$ of $p$ such that $\phi\circ g = g\circ \phi$. As $\phi$ is parabolic, a theorem of Behan \cite[Theorem 6]{Behan} about commuting self-maps of $\D$ implies that $\phi$ and $g$ have the same Denjoy--Wolff point (see also \cite[Theorem 4.10.3]{Abate}). That is, $\tau$ is a fixed point of $g$ and we have reached a contradiction.
	\end{proof}

Before proving Theorem \ref{th:poggi conjecture} from the Introduction, let us formally describe what zero and non-zero height means for a BISBS. A \emph{horodisc based at $\zeta\in\partial\D$} is a set of the form
\[
H(\zeta,R)=\left\{z\in\D\colon \frac{\lvert \zeta-z\rvert^2}{1-\lvert z\rvert^2}<R\right\},
\]
for some $R>0$. This is actually the Euclidean disc $D\left(\frac{\zeta}{R+1},\frac{R}{R+1}\right)$, which is tangent to $\partial\D$ at $\zeta$. Direct computations lead to the following estimate about hyperbolic distances in a horodisc; we present a sketch of the proof for the sake of completeness.

\begin{lm}\label{lm:horodisc is conformal}
Let $H(\zeta,R)$ be a horodisc based at $\zeta\in\partial\D$, for some $R>0$. If $z_0\in H(\zeta,R)$, then
\[
\limsup_{r\to1^-}\lvert d_{H(\zeta,R)}(z_0,r\zeta)-d_\D(z_0,r\zeta)\rvert<+\infty.
\]
\end{lm}

\begin{proof}
By applying a rotation, we can assume that $\zeta=1$. Also, using the triangle inequality, it suffices to show the result for $z_0\in(0,1)$. Consider the function $T(z)=\frac{R+1}{R}z -\frac{1}{R}$ that maps $H(1,R)$ conformally onto $\D$. The conformal invariance of the hyperbolic distance and \eqref{eq:hyperbolic distance in D} imply that for any $r\in(z_0,1)$,
\begin{equation}\label{eq:horodisc conformal eq1}
d_{H(1,R)}(z_0,r)=d_\D(T(z_0),T(r))=\frac{1}{2}\log \frac{T(r)}{T(z_0)}=\frac{1}{2}\log \frac{(R+1)r-1}{(R+1)z_0-1}.
\end{equation}
Again by \eqref{eq:hyperbolic distance in D}, 
\begin{equation}\label{eq:horodisc conformal eq2}
d_\D(z_0,r)=\frac{1}{2}\log\frac{r}{z_0}.
\end{equation}
Combining \eqref{eq:horodisc conformal eq1} and \eqref{eq:horodisc conformal eq2} yields the desired result. 
\end{proof}

Suppose that $\phi\colon\D\to\D$ is a non-elliptic map with Denjoy--Wolff point $\tau\in\partial\D$, and let $\{z_n\}_{n\geq0}$ be a BISBS for $\phi$ that converges to $\tau$. We say that $\{z_n\}$ has \emph{non-zero height} if there exists some $R>0$ so that $\{z_n\}\subset H(\zeta,R)$. Otherwise, we say that $\{z_n\}$ has \emph{zero height}. Since $\phi(z_{n+1})=z_n$, Julia's lemma \cite[Theorem 2.1.10]{Abate} tells us that the sequence 
\[
\left\{\frac{\lvert \tau-z_n\rvert^2}{1-\lvert z_n\rvert^2}\right\}
\]
is non-decreasing, and so the distinction between BISBS's of zero and non-zero height is justified.

Horodiscs can also be defined using the hyperbolic geometry of $\D$ as follows (see \cite[Proposition 2.1.4]{Abate}):
\begin{equation}\label{eq:hyperbolic definition of horodisc}
H(\zeta,R)=\left\{z\in\D\colon \lim_{w\to\zeta}\left(d_\D(z,w) -d_\D(0,w)\right)<\frac{1}{2} \log R\right\}.
\end{equation}

The next lemma determines the height of backward sequences for a specific class of univalent functions. 

\begin{lm}\label{lm:fat koebe}
Suppose that $\Omega\subsetneq\C$ is a simply connected Koenigs-type domain and let $p\colon\D\to\Omega$ be a Riemann map. Define the non-elliptic map $\phi\colon \D\to\D$ with $\phi(z)=p^{-1}(p(z)+1)$. If $\Omega$ contains the half-planes $H^+=\{z\in\C\colon \Im\,z>b\}$ and $H^-=\{z\in\C\colon \Im\,z<a\}$, for some $a<b$, then any BISBS for $\phi$ that converges to its Denjoy--Wolff point has zero height. 
\end{lm}

\begin{proof}
By conjugating with a Euclidean rotation, we can assume that the Denjoy--Wolff point of $\phi$ is 1. Since $\Omega$ is a simply connected Koenigs-type domain and contains two horizontal half-planes, there exist some $y_2>y_0>y_1$ and $x_0\in\R$ such that
\[
\C\setminus\left\{z\in\C\colon \Re\,z\leq x_0\,\text{and}\, \Im\,z\in[y_1,y_2]\right\}\subset\Omega\subset \C\setminus\{x+iy_0\colon x\in(-\infty,x_0]\}.
\]
Applying a translation, we can assume that $x_0=-1$ and $y_0=0$. So,
\begin{equation}\label{eq:fat koebe eq1}
D\vcentcolon=\C\setminus\left\{z\in\C\colon \Re\,z\leq -1\,\text{and}\, \Im\,z\in[y_1,y_2]\right\}\subset\Omega\subset \C\setminus(-\infty,-1]=\vcentcolon K.
\end{equation}
Suppose that $\{z_n\}_{n\geq0}$ is a BISBS for $\phi$ that converges to 1. According to Theorems \ref{thm:BISBS} and \ref{thm:convergence of BISBS}, and the inclusion \eqref{eq:fat koebe eq1}, such a backward sequence exists. We show that $\{z_n\}$ has zero height. That is, for every $R>0$ large enough, there exists some $n_0\in\N$ such that $z_n\notin H(1,R)$, for all $n\geq n_0$. Write $w_0=p(z_0)$, so that $p(z_n)=w_0-n$, for all $n\in\N$.\\
The function $h\colon\D\to K$ with $h(z)=\left(\frac{1+z}{1-z}\right)^2-1$ is the unique Riemann map of $K$ with $h(0)=0$ and $h'(0)>0$. Direct computations show that
\begin{equation}\label{eq:fat koebe eq2}
E_R\vcentcolon=h(H(1,R))=\left\{x+iy\in \C\colon x+\left(\frac{R}{2}y\right)^2>\frac{1}{R^2}-1\right\}.
\end{equation}
So, for any $R>0$, there exists some $n_0\in\N$ such that $w_0-n\notin E_R$, for all $n\geq n_0$. Since $h$ is a hyperbolic isometry, the hyperbolic definition of horodiscs in \eqref{eq:hyperbolic definition of horodisc} tells us that 
\begin{equation}\label{eq:fat koebe eq3}
\lim_{r\to1^-}\left(d_K(w_0-n,h(r)) -d_K(0,h(r))\right)\xrightarrow{n\to+\infty}+\infty.
\end{equation}
Note that there exists some $R_0$, such that $E_{R_0}\subset D \subset\Omega$. Fix some $a_0\in E_{R_0}$. Then, for $r$ sufficiently close to 1, $h(r)\in E_{R_0}$. So,
\begin{align}\label{eq:fat koebe eq4}
d_\Omega(w_0-n, h(r))-&d_\Omega(0,h(r))\geq d_\Omega(w_0-n,h(r))-d_\Omega(a_0,h(r))-d_\Omega(a_0,0)\nonumber\\
	&\geq d_K(w_0-n,h(r))-d_{E_{R_0}}(a_0,h(r))-d_\Omega(a_0,0)\nonumber\\
	&\geq d_K(w_0-n,h(r))-d_K(a_0,h(r))+d_K(a_0,h(r))\nonumber\\
	&\quad\quad-d_{E_{R_0}}(a_0,h(r))-d_\Omega(a_0,0).
\end{align}
The quantity $d_K(a_0,h(r))-d_{E_{R_0}}(a_0,h(r))$ is bounded for all $r$ due to Lemma \ref{lm:horodisc is conformal}. So, taking limits $r\to1^-$ and $n\to+\infty$ in \eqref{eq:fat koebe eq4}, while using the limit \eqref{eq:fat koebe eq3}, yields 
\[
\lim_{r\to1^-}\left(d_\Omega(w_0-n,h(r))-d_\Omega(0,h(r))\right)\xrightarrow{n\to+\infty}+\infty.
\]
Noting that $p^{-1}(h(r))\to1$ as $r\to1^-$, we get that the BISBS $\{z_n\}$ escapes every horodisc of $\D$ and so has zero height. 
\end{proof}

\medskip

\begin{proof}[Proof of Theorem \ref{th:poggi conjecture}]
Let $\phi\colon\D\to\D$ be a univalent non-elliptic map with Denjoy--Wolff point $\tau\in\partial\D$. Suppose that $\{z_n\}_{n\geq0},\{\tilde{z}_n\}_{n\geq0}\subset\D$ are BISBS's for $\phi$ that both converge to $\tau$. Assuming that $\{z_n\}$ has non-zero height, we are going to show that the same holds for $\{\tilde{z}_n\}$. From \eqref{eq:hyperbolic definition of horodisc}, there exists some $R>0$ such that 
\begin{equation}\label{eq:poggi proof eq1}
\lim_{z\to\tau}(d_\D(z_n,z)-d_\D(0,z))<\frac{1}{2}\log R, \quad \text{for all }n\in\N\cup\{0\}.
\end{equation}
Since $\phi$ is univalent, there exist a simply connected Koenigs-type domain $\Omega\neq\C$ and a Riemann map $p\colon\D\to\Omega$ such that $p(\phi(z))=p(z)+1$, for all $z\in\D$ (see \cite[Theorem 1.1]{Arosio-Bracci} for this statement in complete generality). If we write $w_0=p(z_0)$ and $\tilde{w}_0=p(\tilde{z}_0)$, then $p(z_n)=w_0-n$ and $p(\tilde{z}_n)=\tilde{w}_0-n$, for all $n\in\N$.\\
By post-composing $p$ with a translation and $\phi$ with an automorphism of $\D$, we can assume that $p$ is the unique Riemann map with $p(0)=0$ and $p'(0)>0$. This normalization does not affect the height of any BISBS for $\phi$. So, Theorems \ref{thm:BISBS} and \ref{thm:convergence of BISBS} are applicable to $\{z_n\}$, and tell us that there exist curves $\delta_n\colon[0,1]\to\Omega$ and a horizontal half-plane $H\subset\Omega$ with the following properties: $\delta_n(0)=w_0-n,\, \delta_n(1)=w_0-n-1$, there exist constants $c,K>0$ such that $\mathrm{dist}([\delta_n],\partial\Omega)>c$ and $\ell(\delta_n)<K$, and the curve $\delta\vcentcolon=\delta_1\dotplus \delta_2\dotplus\cdots$ is $\Omega$-equivalent to the half-line $\{\xi_0+t\colon t\geq0\}$, for some $\xi_0\in H$. Similarly, for $\{\tilde{z}_n\}$ we can find curves $\tilde{\delta}_n$ in $\Omega$ joining $\tilde{w}_0-n$ and $\tilde{w}_0-n-1$, with $\mathrm{dist}([\tilde{\delta}_n],\partial\Omega)>c$ and $\ell(\tilde{\delta}_n)<K$, and a horizontal half-plane $\widetilde{H}$ such that $\tilde{\delta}\vcentcolon=\tilde{\delta}_1\dotplus \tilde{\delta}_2\dotplus\cdots$ is $\Omega$-equivalent to a half-line $\{\tilde{\xi}_0+t\colon t\geq0\}$, for some $\tilde{\xi}_0\in \widetilde{H}$. Since $\phi$ has a BISBS of non-zero height, Lemma \ref{lm:fat koebe} implies that $\Omega$ cannot contain both a lower and an upper half-plane. Thus, $H$ and $\widetilde{H}$ intersect, meaning that we can assume that $H=\widetilde{H}$ and $\xi_0=\tilde{\xi}_0$. Since $\Omega$ does not contain any lower half-plane, there exists some $\zeta_0\in\partial\Omega$ with $\Im\zeta_0<\Im\delta(t), \Im\tilde{\delta}(t)$, for all $t\in[0,+\infty)$, and $\{\zeta_0-n\colon n\in\N\}\subset\partial\Omega$.\\
As the function $p$ is a hyperbolic isometry from $\D$ to $\Omega$, \eqref{eq:poggi proof eq1} is equivalent to 
\begin{equation}\label{eq:poggi proof eq2}
\lim_{z\to\tau}(d_\Omega(w_0-n,p(z))-d_\Omega(0,p(z)))<\frac{1}{2}\log R, \quad \text{for all }n\in\N\cup\{0\}.
\end{equation}
Our goal is to show that there exists a constant $C>0$ such that
\begin{equation}\label{eq:poggi proof eq3}
d_\Omega(w_0-n,\tilde{w}_0-n)\leq C, \quad \text{for all } n\in\N.
\end{equation}
Observe that a combination of \eqref{eq:poggi proof eq2} and \eqref{eq:poggi proof eq3} would imply that
\[
\lim_{z\to\tau}(d_\Omega(\tilde{w}_0-n,p(z))-d_\Omega(0,p(z)))<C+\frac{1}{2}\log R, \quad \text{for all }n\in\N,
\]
meaning that the BISBS $\{\tilde{z}_n\}$ has non-zero height, and our proof would be complete.\\
To prove \eqref{eq:poggi proof eq3}, we first claim that, up to homotopy, the curves $\delta_n$ and $\tilde{\delta}_n$ can be chosen so that $[\delta_n]\cap H\neq\emptyset$ and $[\tilde{\delta}_n]\cap H\neq\emptyset$, for all $n\in\N$. We prove this for $\delta_n$; the arguments for $\tilde{\delta}_n$ are similar. Consider the curve $\delta^+\vcentcolon= \delta_0\dotplus (\delta_0+1)\dotplus (\delta_0+2)\dotplus\cdots$. If $B$ is the closed set obtained by taking the union of $[\delta]\cup[\delta^+]$ and the bounded connected components of $\C\setminus\left([\delta]\cup[\delta^+]\right)$, then $B$ separates $\C$ into two domains, $\C^+$ and $\C^-$. Let $\C^+$ be the domain which is unbounded above. If $\C^+$ intersects $\partial\Omega$, then because $\Omega$ is simply connected, $\C^+$ contains an unbounded connected component of $\partial\Omega$, say $D$. In particular, $D\subset\C^+\setminus H$. An application of Lemma \ref{lm:gamma and gamma- not equivalent} to the domain $\C\setminus\left(D\cup\{\zeta_0-n\colon n\in\N\}\right)$ that contains $\Omega$, would yield that $\delta$ and the half-line $\{\xi_0+t\colon t\geq0\}$ are not $\Omega$-equivalent, which is a contradiction. Thus, $\C^+\subset\Omega$. This means that each $\delta_n$ is homotopic in $\Omega$ to a curve that intersects the half-plane $H$. Also, these homotopies can be chosen so that the deformed $\delta_n$ have Euclidean length that is uniformly bounded above and their distance from $\partial\Omega$ is uniformly bounded below. This concludes the proof of our claim.\\
So, if $t_n\in[0,1]$ is such that $\Im\delta_n(t_n)=\max\{\Im\delta_n(t)\colon t\in[0,1]\}$, then $\delta_n(t_n)\in H$ for all $n\geq n_0$. Similarly, $\tilde{\delta}_n(\tilde{t}_n)\in H$ for all $n\geq n_0$, where $\tilde{t}_n\in[0,1]$ is such that $\Im\tilde{\delta}_n(\tilde{t}_n)=\max\{\Im\tilde{\delta}_n(t)\colon t\in[0,1]\}$. Since the lengths $\ell(\delta_n)$ and $\ell(\tilde{\delta}_n)$ are uniformly bounded for all $n$, we can find a constant $M>0$ such that 
\[
-M< \Im\delta_n(t_n),\Im\tilde{\delta}_n(\tilde{t}_n)<M,
\]
and
\[
-M-n<\Re\delta_n(t_n),\Re\tilde{\delta}_n(\tilde{t}_n)<M-n,
\]
for all $n\geq n_0$. Therefore, the sequences $\{\lvert -n+ 2\lvert a \rvert i -\delta_n(t_n)\rvert \}_{n\geq n_0}$ and $\{\lvert -n+ 2\lvert a \rvert i -\tilde{\delta}_n(\tilde{t}_n)\rvert \}_{n\geq n_0}$ are both bounded. Because 
\[
\mathrm{dist}([\delta_n],\partial\Omega),\,\mathrm{dist}([\tilde{\delta}_n],\partial\Omega)>c,
\]
and points of $\partial\Omega$ accumulate on $\partial H$, there exists some $\epsilon>0$ so that $a+\epsilon<\Im\delta(t_n),\Im\tilde{\delta}_n(\tilde{t}_n)$, for all $n\geq n_0$. We conclude that there exists some constant $M'>0$ such that for all $n\geq n_0$,
\begin{align}\label{eq:poggi proof eq4}
d_H(\delta_n(t_n),\tilde{\delta}_n(\tilde{t}_n))&\leq d_H(-n+ 2\lvert a \rvert i,\delta_n(t_n))+ d_H(-n+ 2\lvert a \rvert i,\tilde{\delta}_n(\tilde{t}_n))\nonumber\\
&<M'.
\end{align}
So, for all $n\geq n_0$,
\begin{align}\label{eq:poggi proof eq5}
d_\Omega(w_0-n,\tilde{w}_0-n)&\leq d_\Omega(w_0-n,\delta_n(t_n))+d_\Omega(\delta_n(t_n),\tilde{\delta}_n(\tilde{t}_n))\nonumber\\
	&\quad\quad+d_\Omega(\tilde{\delta}_n(\tilde{t}_n),\tilde{w}_0-n)\nonumber\\
	&\leq \ell_\Omega(\delta_n) + d_H(\delta_n(t_n),\tilde{\delta}_n(\tilde{t}_n)) +\ell_\Omega(\tilde{\delta}_n)\nonumber \\
	&\leq \ell_\Omega(\delta_n) + M' +\ell_\Omega(\tilde{\delta}_n).
\end{align}
Using \eqref{eq:quasihyperbolic estimate}, we get that
\begin{align}\label{eq:poggi proof eq6}
\ell_\Omega(\delta_n)&=\int_0^1\lambda_\Omega(\delta_n(t))\lvert \delta_n'(t)\rvert dt\nonumber\\
&\leq \int_0^1\frac{1}{\mathrm{dist}(\delta_n(t),\partial\Omega)}\lvert \delta_n'(t)\rvert dt\leq \frac{1}{c} \ell(\delta_n)\leq \frac{K}{c},
\end{align}
and the same estimate holds for $\ell_\Omega(\tilde{\delta}_n)$. Combining \eqref{eq:poggi proof eq5} and \eqref{eq:poggi proof eq6} yields \eqref{eq:poggi proof eq3}.
\end{proof}

\section{Blaschke orbits}\label{sect:Blaschke}

		We now disprove Conjecture \ref{conj:CDMP}. A sequence $\{z_n\}\subset\D$ is called a \textit{Blaschke sequence} if
		\begin{equation}\label{eq:Blaschke}
			\sum_{n=1}^{+\infty}(1-\lvert z_n\rvert)<+\infty.
		\end{equation}
		Note that Blaschke sequences can only accumulate on $\partial\D$. By the formula of the hyperbolic distance in the unit disc \eqref{eq:hyperbolic distance in D}, we can see that $\{z_n\}$ is a Blaschke sequence if and only if
		\begin{equation}\label{eq:hyperbolic Blaschke}
\sum_{n=1}^{+\infty}e^{-2d_\D(0,z_n)}<+\infty.	
		\end{equation}
		Suppose that $\phi\colon\D\to\D$ is a non-elliptic, holomorphic map. Recall from the Introduction that, given $z_0\in\D$, we say that the orbit $\{\phi_n(z_0)\}$ is a \emph{Blaschke orbit}, if it is a Blaschke sequence of $\D$. An application of the triangle inequality and the Schwarz--Pick lemma shows that if $\phi$ has a Blaschke orbit, then every orbit is Blaschke. 
		
\begin{figure}[ht]
\begin{tikzpicture}
\draw (0,0)--(2,2 );
\draw (0,0)--(1,-1);
\draw[dashed] (1.1,-1.1)--(2,-2);
\draw[domain=0:1, dashed ] plot (\x,-sqrt(\x);
\draw[domain=1:2] plot (\x,-sqrt(\x);
\fill[gray, opacity=.4, domain=1:2] (0,0)--(1,-1) -- plot (\x,-sqrt(\x) -- (2,2) -- cycle;
\filldraw[black] (0,0) circle (1pt) node[left] {-1};
\draw (1.5 ,0) coordinate (A) -- (0,0) coordinate (B) -- (2,2)coordinate (C) pic ["$\frac{\pi}{4}$", draw, angle eccentricity=1.3] {angle};
\end{tikzpicture}
\pdftooltip{}{The domain $\Omega$ used in the counterexample to Conjecture \ref{conj:CDMP}.}
\caption{The domain $\Omega$ used in the counterexample to Conjecture \ref{conj:CDMP}.}\label{fig:counterexample}
\end{figure}
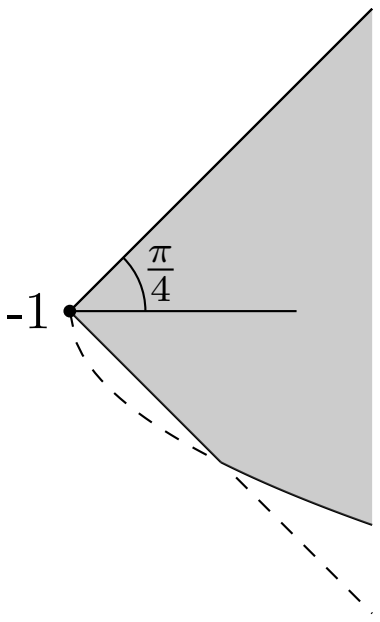

		To construct our counterexample, let 
			\[
			\Omega_1\vcentcolon=\{w\in\C\vcentcolon-1<\mathrm{Re}w<+\infty,\,\sqrt{\mathrm{Re}w+1}<\mathrm{Im}w<\mathrm{Re}w+1\},
			\]
			and 
			\[
			\Omega_2\vcentcolon=\{w\in\C\vcentcolon-\frac{\pi}{4}<\arg (w+1)<\frac{\pi}{4}\}.
			\]
			Consider the simply connected Koenigs-type domain $\Omega\vcentcolon=\Omega_1\cap\Omega_2$, shown in Figure \ref{fig:counterexample}.
			
			Let $p\colon\D\to\Omega$ be the Riemann map with $p(0)=0$ and $p'(0)>0$, and define $\phi(z)=p^{-1}(p(z)+1)$, $z\in\D$. Note that $\phi$ is parabolic, due to Corollary \ref{cor:theorem 1 for simply connected}. In fact, a result of Bonfert-Taylor \cite[Theorem 1.2]{Bonfert} tells us that because $\lim_{n\to+\infty}\textup{dist}(n,\partial\Omega)=+\infty$, $\phi$ is parabolic of zero hyperbolic step. Observe that $p(\phi_n(0))=p(0)+n=n$. We are going to show that $\{\phi_n(0)\}$ is a Blaschke orbit that converges tangentially to the Denjoy--Wolff point of $\phi$. 
					
			Define $\partial\Omega^+\vcentcolon=\{w\in\partial\Omega\vcentcolon\mathrm{Im}w>0\}$ and $\partial\Omega^-\vcentcolon=\partial\Omega\setminus\partial\Omega^+$. Then
			\begin{equation*}
				\lim_{n\to+\infty}\frac{\textup{dist}(n,\partial\Omega^+)}{\textup{dist}(n,\partial\Omega^-)}=+\infty.
			\end{equation*}
			So, from \cite[Theorem 1.2]{Bracci-Roth}, the orbits of $\phi$ converge to the Denjoy--Wolff point tangentially.
			
			Since $p$ is a hyperbolic isometry between $\D$ and $\Omega$, we have that 
			\begin{equation}\label{eq:counterexample 1}
			\sum_{n=0}^{+\infty}e^{-2d_{\D}(0,\phi_n(0))}=\sum_{n=0}^{+\infty}e^{-2d_{\Omega}(0,n)}.
			\end{equation}
			By construction, the domain $\Omega$ is contained in the angular sector $\Omega_2$. Applying the domain monotonicity property of the hyperbolic distance on \eqref{eq:counterexample 1}, we obtain
			\begin{equation}\label{eq:counterexample 2}
				\sum_{n=0}^{+\infty}e^{-2d_{\D}(0,\phi_n(0))}\leq \sum_{n=0}^{+\infty}e^{-2d_{\Omega_2}(0,n)}.
			\end{equation}
			The function
		\[			
			g(z)=\frac{(z+1)^2-1}{(z+1)^2+1},
		\]
		maps $\Omega_2$ conformally onto $\D$. Also, because $\Omega_2$ is symmetric with respect to the real axis, the interval $(-1,+\infty)$ is a hyperbolic geodesic of $\Omega_2$ (see \cite[Proposition 6.1.3]{BCDM-Book}). Thus, for all $n\in\N$,
			\begin{align}\label{eq:counterexample 3}
			d_{\Omega_2}(0,n)&=\int_0^n \lambda_{\Omega_2}(t)dt=\int_0^n \lambda_{\D}(g(t))\lvert g'(t)\rvert dt\nonumber\\
			&=\int_0^n \frac{(t+1)}{(t+1)^2}dt=\log(n+1).
			\end{align}		
			 With \eqref{eq:counterexample 2} and \eqref{eq:counterexample 3} we conclude that
			\begin{equation*}
				\sum_{n=0}^{+\infty}e^{-2d_{\D}(0,\phi_n(0))}\leq \sum_{n=0}^{+\infty}\frac{1}{(n+1)^2}<+\infty.
			\end{equation*}

\end{document}